\documentclass[11pt,a4paper]{article}
\usepackage[utf8]{inputenc}
\usepackage[T1]{fontenc}
\usepackage{amsmath,amssymb,amsthm,mathtools}
\usepackage[margin=2.6cm]{geometry}
\usepackage{enumitem}
\usepackage{booktabs}
\usepackage{microtype}
\usepackage{xcolor}
\usepackage{graphicx}
\usepackage{tikz}
\usetikzlibrary{arrows.meta,decorations.markings}
\usetikzlibrary{decorations.pathmorphing,calc}
\usepackage[colorlinks=true,linkcolor=blue!60!black,citecolor=blue!60!black,urlcolor=blue!60!black]{hyperref}

\usepackage{cleveref}
\theoremstyle{plain}
\newtheorem{theorem}{Theorem}[section]
\newtheorem{proposition}[theorem]{Proposition}
\newtheorem{lemma}[theorem]{Lemma}

\theoremstyle{definition}

\newtheorem{remark}[theorem]{Remark}

\newcommand{\R}{\mathbb{R}}

\newcommand{\supp}{\operatorname{supp}}

\newcommand{\e}{\varepsilon}
\usepackage[
    backend=biber,
    style=alphabetic,
    doi=true,
    isbn=false,
    url=false,
    maxbibnames=999,
    eprint=false
]{biblatex}

\AtEveryBibitem{\clearfield{note}}

\title{Improved bounds for the Hausdorff dimension of Liouville quantum gravity}
\author{
Carlos Cardoso-Perelló\thanks{Department of Statistics,
  Columbia University. \href{mailto:cc5415@columbia.edu}{cc5415@columbia.edu}}
  \and
  Andres Contreras Hip\thanks{Department of Mathematics,
  Columbia University. \href{mailto:aac2304@columbia.edu}{aac2304@columbia.edu}}
}
\date{December 4, 2026}
\begin{document}
\maketitle
\vspace{-2em}
\begin{abstract}
We establish strict improvements to the bounds of Gwynne
and Pfeffer \cite{GP19} on the Hausdorff dimension $d_\gamma$ of
Liouville quantum gravity (LQG) for
$\gamma\in(0,2), \gamma\neq\sqrt{8/3}$ by refining
length estimates for Liouville first passage percolation
(LFPP) geodesics.

Our main ingredient is a concentration theorem for annular events of the Gaussian free field,
which allows us to quantify the regions that LFPP geodesics
can visit across multiple scales. Combining these geometric estimates with H\"older
interpolation, we obtain strictly improved comparison
inequalities for LFPP scaling exponents, from which
our dimension bounds follow.
\end{abstract}

\section{Introduction}

Liouville quantum gravity (LQG) is a model of random 
two-dimensional geometry which arises naturally in the study 
of random planar maps and conformal field theory. Informally, 
given a whole-plane Gaussian free field (GFF) $h$ and a 
parameter $\gamma\in(0,2)$, one seeks to endow the complex 
plane with the random Riemannian metric
\[
e^{\gamma h(z)}|dz|^2,
\]
called the $\gamma$-LQG metric. Since the GFF is a random distribution rather than a 
pointwise-defined function, this expression does not define 
a Riemannian metric in the usual sense. We refer to 
\cite{DS11,BerestyckiPowell} for an introduction to the GFF and the construction of LQG, and to \cite{DDG22} for an introduction to the LQG metric and its construction.

One approach to constructing a metric associated with the 
above expression is through \emph{Liouville first passage 
percolation} (LFPP). Let $h_\varepsilon$ be a mollification 
of $h$ at scale $\varepsilon>0$. For $\xi>0$, we define the 
$(\xi,\varepsilon)$-LFPP distance between two points 
$z,w\in\mathbb C$ by
\[
D_\xi^\varepsilon(z,w)
:=
\inf_{P\in\mathcal P(z,w)}
\int_0^1 e^{\xi h_\varepsilon(P(t))}|\dot P(t)|\,dt,
\]
where $\mathcal P(z,w)$ denotes the collection of absolutely 
continuous paths joining $z$ and $w$. Thus, LFPP assigns a 
random length to each path, with the cost of traversing a 
region determined by the values of the mollified GFF in 
that region.

For each $\gamma\in(0,2)$, there exists a parameter
$\xi=\xi_\gamma$ for which, after a suitable renormalization,
the LFPP metrics converge in probability to the
$\gamma$-LQG metric $D_\gamma$. The tightness, existence and 
uniqueness of these metrics were established in 
\cite{DDDF,DFGPS,GM-exist}. The parameter $\xi_\gamma$ is 
related to the almost sure Hausdorff dimension $d_\gamma$ 
of the metric space $(\mathbb C,D_\gamma)$ through $\xi_\gamma={\gamma}/{d_\gamma}$ \cite{DG18,GP-KPZ}.

Determining $d_\gamma$ as a function of $\gamma$ remains 
one of the central open problems in LQG. A notable exception 
is the case $\gamma_*:=\sqrt{{8}/{3}}$, where $d_{\gamma_*}=4$. This follows from the work of Miller and Sheffield
\cite{MS-BM1,MS-BM2}, who constructed the
$\sqrt{8/3}$-LQG metric and identified the resulting
unit-area quantum sphere with the Brownian map
as a random metric measure space.
The Brownian map, introduced in \cite{MM06},
has almost surely Hausdorff dimension four
\cite{LG07}. This makes $\gamma_*$ a 
particularly useful reference point when studying the 
function $\gamma\mapsto d_\gamma$. Indeed, several of the 
known bounds on $d_\gamma$ are obtained by comparing LFPP 
distances at different values of $\xi$ with those at 
$\xi_*:=\xi_{\gamma_*}=1/\sqrt{6}$, for which the 
corresponding dimension is known.

Although no exact formula for $d_\gamma$ is known for general 
$\gamma\in(0,2)$, several upper and lower bounds have been 
established. Of particular interest to us are the bounds of 
Ding and Gwynne \cite{DG18} and Gwynne and Pfeffer 
\cite{GP19}. To describe these, we introduce the functions
\begin{align*}
R(\gamma)
&:=
\frac{12+3\gamma^2+(3\sqrt{10}-\sqrt{6})\gamma}
{4+\sqrt{15}},\\
P(\gamma)
&:=
\frac{4+\gamma^2+\sqrt{16+2\gamma^2+\gamma^4}}{3},\\
\operatorname{KPZ}(\gamma)
&:=
\frac{4+\gamma^2+\sqrt{16+\gamma^4}}{4}.
\end{align*}
The bound corresponding to $R$ was obtained by Gwynne and 
Pfeffer \cite{GP19} by comparing LFPP distances at distinct 
values of the parameter $\xi$, using estimates on the 
abundance of thick and thin points of the GFF. The bounds 
corresponding to $P$ and $\operatorname{KPZ}$ are due to 
Ding and Gwynne \cite{DG18}, with the latter derived using techniques originating in the work of Knizhnik, Polyakov and Zamolodchikov \cite{KPZ88}. Combining these results with the bounds in 
\cite{Ang19,DG18} yields
\begin{align*}
\max\left\{
R(\gamma),\operatorname{KPZ}(\gamma),
2+\frac{\gamma^2}{2}
\right\}
&\leq d_\gamma \leq
\min\left\{
P(\gamma),
2+\frac{\gamma^2}{2}+\sqrt{2}\gamma
\right\},
\quad \gamma\in(0,\gamma_*],\\
P(\gamma)
&\leq d_\gamma\leq R(\gamma),
\quad \gamma\in[\gamma_*,2).
\end{align*}
An interesting feature of these bounds is that the roles 
of $R$ and $P$ are reversed at $\gamma_*$. Furthermore, 
both functions coincide at $\gamma_*$ and recover the 
known value $d_{\gamma_*}=4$.

The aim of this paper is to improve the bounds of Gwynne 
and Pfeffer \cite{GP19} on both sides of $\gamma_*$. Our 
approach consists in exploiting the geometry of LFPP 
geodesics to obtain finer estimates on the regions of 
the GFF which they visit. More precisely, we use a 
concentration result for annular events of the GFF, due 
to Gwynne and Miller \cite[Lemma 3.1]{GM-local}, to obtain 
a strict improvement in the comparison inequalities for 
LFPP scaling exponents. As a consequence, we obtain the 
following bounds on $d_\gamma$.

\begin{theorem}
\label{thm:main_dimension_bounds}
Let $\gamma_*=\sqrt{8/3}$ and, for $\tau\in[0,1)$, define
\[
R_\tau(\gamma):=
\frac{
12+3\gamma^2+(3\sqrt{10}-\sqrt{6}-6\tau)\gamma
}{
4+\sqrt{15}-\sqrt{6}\tau
}.
\]
Then the following hold:
\begin{enumerate}
    \item There exists a deterministic constant 
    $\tau\in(0,1)$ such that, for every 
    $\gamma\in(0,\gamma_*)$,
    \[
    d_\gamma\geq R_\tau(\gamma)>R_0(\gamma).
    \]

    \item For every $\gamma\in(\gamma_*,2)$, there exists
    a deterministic constant $\tau_\gamma\in(0,1)$ 
    such that
    \[
    d_\gamma\leq R_{\tau_\gamma}(\gamma)<R_0(\gamma).
    \]
\end{enumerate}
\end{theorem}

Note that $R_0=R$, so that \Cref{thm:main_dimension_bounds}
provides a strict improvement of the bounds of 
\cite{GP19} for every 
$\gamma\in(0,2)\setminus\{\gamma_*\}$. Additionally, 
the improvement in the lower bound is uniform in the 
sense that the same choice of $\tau>0$ is valid for all
$\gamma\in(0,\gamma_*)$, whereas the constant 
$\tau_\gamma$ appearing in the upper bound may depend 
on $\gamma$. We emphasize that the improvement 
parameters $\tau$ and $\tau_\gamma$ are non-explicit.

\medskip
\noindent\textbf{Sketch of the proof.}
There is a close connection between the Hausdorff 
dimension of LQG and the rate at which LFPP distances 
scale as $\varepsilon\downarrow0$. More precisely, let 
$\lambda(\xi)$ be the LFPP scaling exponent, so that, 
for two disjoint non-trivial compact connected sets 
$K_1,K_2$ in a suitable domain $U$, as $\varepsilon\to 0$,
\[
D_\xi^\varepsilon(K_1,K_2;U)
=
\varepsilon^{\lambda(\xi)+o_{\mathbb P}(1)}.
\]
It follows from \cite{DG18,DG20b,GM-exist} that
\[
\lambda(\xi_\gamma)
=
1-\frac{2+\gamma^2/2}{d_\gamma},
\qquad
\xi_\gamma=\frac{\gamma}{d_\gamma}.
\]
Furthermore, the map $\gamma\mapsto\xi_\gamma$ is 
continuous and strictly increasing \cite{DG18}, and
\[
\xi_*=\frac{1}{\sqrt{6}},
\qquad
\lambda(\xi_*)=\frac{1}{6}.
\]
Thus, in order to obtain bounds on $d_\gamma$, it suffices 
to obtain appropriate estimates on $\lambda$.

Our proof builds upon the H\"older interpolation argument
of \cite{GP19}, combined with a finer analysis of the
occupation measure of LFPP geodesics. Set $\xi_2:=\lim_{\gamma\uparrow 2}\xi_\gamma$. Fix $\xi\in(0,\xi_2)$, $\eta\in[0,\xi)$, $a>0$, and let 
$P_\xi^\varepsilon$ be a $(\xi,\varepsilon)$-LFPP 
geodesic joining two fixed disjoint sets $K_1$ and $K_2$ 
in a compact square $S$ attaining the infimum in $D_\xi^\varepsilon(K_1,K_2;S)$. Setting
\[
\theta:=\frac{\eta+a}{\xi+a}\in(0,1),
\]
we have $\eta=\theta\xi-(1-\theta)a$, and so 
H\"older's inequality yields
\begin{align*}
D_\eta^\varepsilon(K_1,K_2;S)
&\leq
\int_{P_\xi^\varepsilon}
e^{\eta h_\varepsilon(s)}\,ds\\
&\leq
\left(
\int_{P_\xi^\varepsilon}
e^{\xi h_\varepsilon(s)}\,ds
\right)^\theta
\left(
\int_{P_\xi^\varepsilon}
e^{-a h_\varepsilon(s)}\,ds
\right)^{1-\theta}\\
&=
D_\xi^\varepsilon(K_1,K_2;S)^\theta
Z_a^\varepsilon(P_\xi^\varepsilon)^{1-\theta},
\end{align*}
where, for a path $P$, we define
\[
Z_a^\varepsilon(P):=
\int_P e^{-a h_\varepsilon(s)}\,ds.
\]
Consequently, the problem of comparing the LFPP scaling
exponents at $\eta$ and $\xi$ reduces to analyzing the asymptotics of $Z_a^\varepsilon(P_\xi^\varepsilon)$ as $\varepsilon\to 0$.

A preliminary estimate, which can be obtained using 
arguments analogous to those in \cite{GP19}, is
\begin{equation}
    \label{eq:Z_prelim_estimate}
    Z_a^\varepsilon(P_\xi^\varepsilon)
    \leq
    \varepsilon^{-1-a^2/2+o_{\mathbb P}(1)}.
\end{equation}
To see this, partition $S$ into cells of side length 
$\varepsilon$. By geodesic minimality, the Euclidean 
length spent by $P_\xi^\varepsilon$ in each such cell 
is bounded above by the LFPP length of a suitable 
straight-line competitor divided by the minimum of 
$e^{\xi h_\varepsilon}$ over the cell. Combining this 
with local oscillation estimates for the mollified GFF 
shows that the Euclidean length spent by the geodesic 
in any given cell is at most 
$\varepsilon^{1-o_{\mathbb P}(1)}$, simultaneously 
over all cells. Hence
\begin{equation}
    \label{eq:Z_bd_sum}
Z_a^\varepsilon(P_\xi^\varepsilon)
\leq
\varepsilon^{1-o_{\mathbb P}(1)}
\sum_{Q^\varepsilon\in\mathbf Q^\varepsilon}
e^{-a h_\varepsilon(z_{Q^\varepsilon})},
\end{equation}
where $\mathbf Q^\varepsilon$ denotes the partition of 
$S$ and $z_{Q^\varepsilon}$ is the center of the cell 
$Q^\varepsilon$. Since the variance of 
$h_\varepsilon(z_{Q^\varepsilon})$ is bounded above by 
$\log\varepsilon^{-1}+O(1)$, its Gaussian exponential 
moments, together with Markov's inequality, give
\eqref{eq:Z_prelim_estimate}.

Our main contribution is a polynomial improvement of 
\eqref{eq:Z_prelim_estimate}. Namely, for every fixed 
$a>0$ and $\xi\in (0,\xi_2)$, we obtain a constant $\delta(\xi,a)>0$ such 
that
\[
Z_a^\varepsilon(P^\varepsilon_\xi)
\leq
\varepsilon^{-1-a^2/2+\delta(\xi,a)+o_{\mathbb P}(1)},
\]
uniformly over the $(\xi,\varepsilon)$-LFPP geodesics 
joining the prescribed endpoint sets in $S$.

The idea behind this improvement is that, in obtaining
\eqref{eq:Z_prelim_estimate}, we have not made use of 
the fact that the geodesic does not visit every cell 
in $S$. In particular, the sum appearing in \eqref{eq:Z_bd_sum} can be restricted to those cells 
which may be visited by a geodesic. We show 
that this restriction results in an improved estimate.
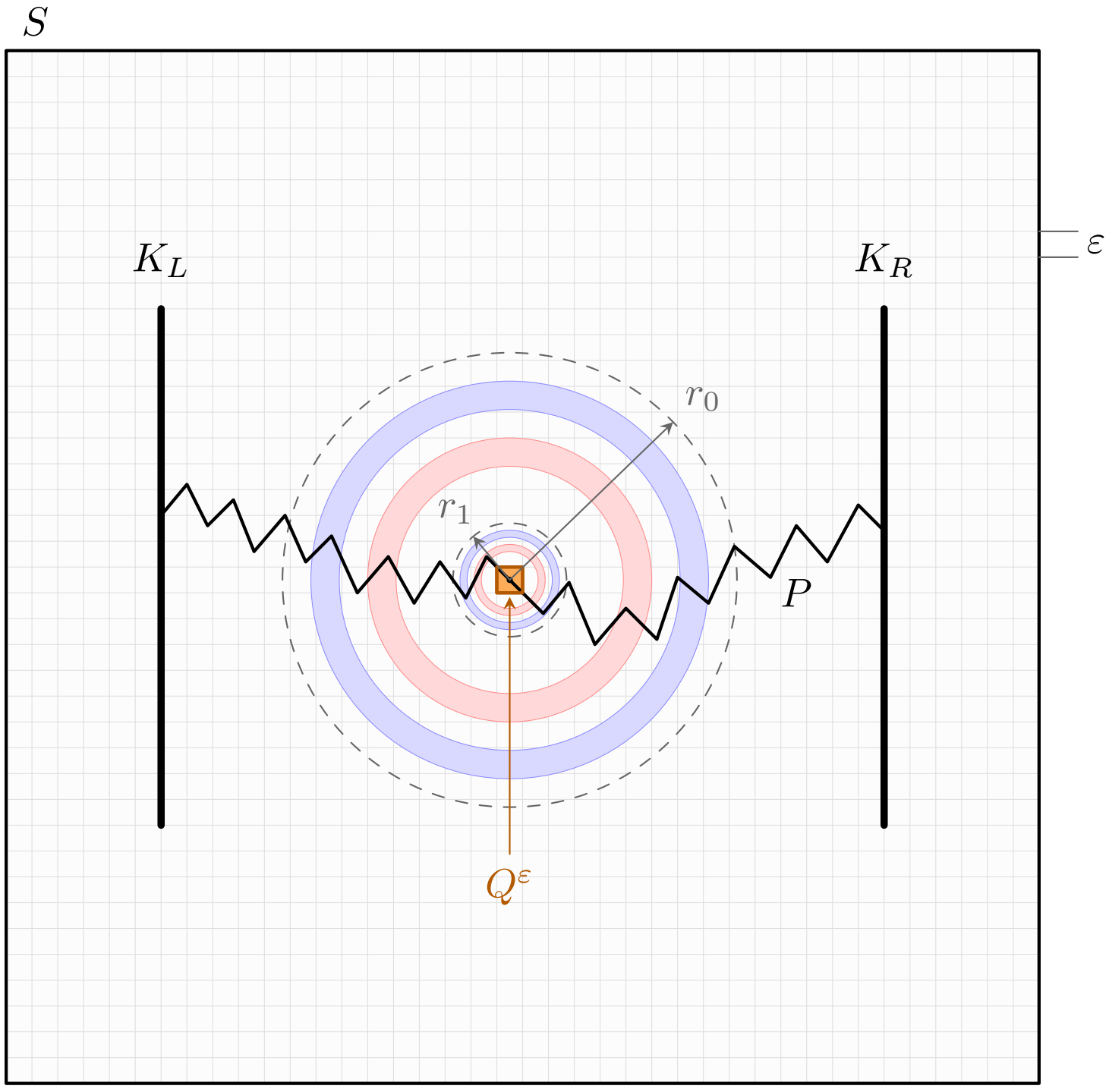
\begin{figure}[htbp]
\centering
\begin{tikzpicture}[
    scale=4.5,
    font=\small,
    >=stealth,
    line cap=round,
    line join=round
]

    \fill[gray!2] (-1,-1) rectangle (1,1);

    \draw[gray!25,very thin,step=0.05]
        (-1,-1) grid (1,1);

    \draw[thick] (-1,-1) rectangle (1,1);

    \node[above right] at (-1,1) {$S$};

\draw[gray!80!black,thin]
    (1,0.60) -- (1.075,0.60);

\draw[gray!80!black,thin]
    (1,0.65) -- (1.075,0.65);

\node[right,inner sep=2pt]
    at (1.075,0.625) {$\varepsilon$};
    \draw[black,line width=1.8pt]
        (-0.7,-0.5) -- (-0.7,0.5);

    \draw[black,line width=1.8pt]
        (0.7,-0.5) -- (0.7,0.5);

    \node[above=4pt] at (-0.7,0.5) {$K_L$};
    \node[above=4pt] at (0.7,0.5) {$K_R$};

    \coordinate (z) at (-0.025,-0.025);

    \begin{scope}[shift={(z)}]

        \foreach \R in {0.44,0.11}{

            \fill[red!15,even odd rule]
                (0,0) circle ({0.625*\R})
                (0,0) circle ({0.5*\R});

            \fill[blue!15,even odd rule]
                (0,0) circle ({0.875*\R})
                (0,0) circle ({0.75*\R});

            \foreach \f in {0.5,0.625}{
                \draw[red!45,very thin]
                    (0,0) circle ({\f*\R});
            }

            \foreach \f in {0.75,0.875}{
                \draw[blue!45,very thin]
                    (0,0) circle ({\f*\R});
            }

            \draw[gray!80!black,dashed,thin]
                (0,0) circle (\R);
        }

        \coordinate (rzero) at (45:0.44);
        \coordinate (rone) at (45:0.11);

    \end{scope}

    \filldraw[
        fill=orange!65,
        draw=orange!70!black,
        thick
    ]
        (-0.05,-0.05) rectangle (0,0);

    \draw[black,thick]
        (-0.7,0.10)
        -- (-0.65,0.16)
        -- (-0.61,0.08)
        -- (-0.56,0.13)
        -- (-0.52,0.03)
        -- (-0.46,0.10)
        -- (-0.42,0.01)
        -- (-0.37,0.06)
        -- (-0.32,-0.05)
        -- (-0.26,0.02)
        -- (-0.21,-0.07)
        -- (-0.16,0.01)
        -- (-0.11,-0.06)
        -- (-0.07,0.02)
        -- (z)
        -- (0.04,-0.09)
        -- (0.09,-0.03)
        -- (0.14,-0.15)
        -- (0.20,-0.08)
        -- (0.26,-0.14)
        -- (0.30,-0.02)
        -- (0.36,-0.07)
        -- (0.41,0.04)
        -- (0.48,-0.02)
        -- (0.53,0.08)
        -- (0.59,0.01)
        -- (0.65,0.12)
        -- (0.7,0.07);

    \draw[orange!70!black,thick]
        (-0.05,-0.05) rectangle (0,0);

    \fill (z) circle (0.006);

    \node at (0.53, -0.05) {$P$};

\begin{scope}[shift={(z)}]

    \draw[gray!80!black,thin,->]
        (0,0) -- (44:0.44);

    \node[gray!80!black,anchor=west,inner sep=1pt]
        at (0.33,0.35) {$r_0$};

    \draw[gray!80!black,thin,->]
        (0,0) -- (130:0.11);

    \node[gray!80!black,anchor=south east,inner sep=1pt]
        at (-0.06,0.10) {$r_1$};

\end{scope}

    \node[orange!70!black] (celllabel)
        at (-0.025,-0.62) {$Q^\varepsilon$};

    \draw[orange!70!black,thin,->,shorten >=1pt]
        (celllabel.north) -- (-0.025,-0.05);

\end{tikzpicture}

\caption{The multiscale construction around a cell
$Q^\varepsilon\in\mathbf Q^\varepsilon$ visited by
a left-right LFPP geodesic $P$.
The inner crossing annuli (red) and outer circuit
annuli (blue) are centered at $z_{Q^\varepsilon}$,
and are shown at scales $r_0$ and $r_1=r_0/4$.}
\label{fig:nested_annuli}
\end{figure}
We use the annular blocking construction of
\cite[Sections~3 and~4]{FG}, where it is used to study the roughness of
LQG and LFPP geodesics. Our aim is to control the contribution
of the cells that survive this construction after weighting
each cell by $e^{-a h_\varepsilon(z_{Q^\varepsilon})}$.

Consider two concentric annuli centered at 
the center of a cell $Q^\varepsilon$, with the annuli 
chosen so that the cell lies in the inner disk of 
the innermost annulus (cf.~\Cref{fig:nested_annuli}). Suppose there is a circuit in 
the outer annulus whose LFPP length is strictly smaller 
than the LFPP length of every crossing of the inner 
annulus. As illustrated in \Cref{fig:blocking_circuit},
any excursion of a geodesic into the inner
disk could then be replaced by a shorter path
along the circuit. Consequently, no geodesic whose endpoints 
lie outside the disk bounded by the outer boundary of the outer annulus can visit the cell. We 
refer to such a circuit as a \emph{blocking circuit}, 
and to the event that such a circuit exists as a 
\emph{blocking event}.

We first show, using LFPP tightness \cite{DG20b} and 
the Cameron--Martin theorem for the GFF 
\cite{BerestyckiPowell}, that the probability of a 
blocking event is bounded below by a strictly positive 
constant, uniformly over the relevant annular scales. 
Next, around each cell sufficiently far from the 
boundary and the prescribed endpoint sets, we consider 
a collection of annuli at geometrically separated 
scales. The number of such annuli is logarithmic in 
$\varepsilon^{-1}$ for cells at a fixed positive 
distance from these sets. The concentration theorem 
of Gwynne and Miller \cite[Lemma 3.1]{GM-local} then 
gives an exponentially small upper bound, in the 
number of annuli, on the probability that no blocking 
event occurs. In particular, for cells at a fixed 
positive distance from the boundary and the endpoint 
sets, this probability is polynomially small in 
$\varepsilon$.

There is, however, an additional difficulty, namely 
that the event that a cell may be visited by a geodesic 
is correlated with its weight 
$e^{-a h_\varepsilon(z_{Q^\varepsilon})}$. In order to 
account for this, we apply the Cameron--Martin formula, 
which allows us to absorb the exponential weight into 
a deterministic shift of the GFF. We then show that 
the annular concentration estimate remains applicable 
by comparing blocking events for the shifted field 
with suitable blocking events for the original field.
Summing the resulting estimates over the cells, and 
using separately the cells close to the boundary and 
the endpoint sets, yields the improved estimate on 
$Z_a^\varepsilon(P)$.

Combining this estimate with the above interpolation 
inequality and the definition of $\lambda$, we obtain
\[
\lambda(\eta)\geq
\frac{\eta+a}{\xi+a}\lambda(\xi)
-
\frac{\xi-\eta}{\xi+a}
\left(1+\frac{a^2}{2}-\delta(\xi,a)\right).
\]
In particular, the improvement $\delta(\xi,a)>0$ is 
independent of $\eta$. Taking $\xi=\xi_*$ yields 
a lower bound on $\lambda(\eta)$ for $\eta<\xi_*$, 
whereas taking $\eta=\xi_*$ yields an upper bound on 
$\lambda(\xi)$ for $\xi>\xi_*$. Optimizing the
parameter $a$ in the corresponding comparison 
inequalities gives \Cref{thm:main_dimension_bounds}.

\medskip
\noindent\textbf{Acknowledgments.}
The authors thank Julien Dubédat for helpful discussions about this work
and the preparation of the manuscript.

\medskip
\noindent\textbf{AI Statement.}
The authors used generative artificial intelligence tools
during the preparation of this manuscript, including for
assistance in exploring proof strategies, developing
mathematical arguments, organizing proofs, and improving
the exposition. AI tools were particularly useful when deriving the exact numerical constants to make the arguments outlined in this paper work. The authors have reviewed and verified
the mathematical arguments and take full responsibility
for the content of the manuscript.
\section{Setup and notation}
 We define the square $S := [-\frac{1}{4},\frac{1}{4}]^2$, and the line segments $K_L := \{-\frac{1}{8}\}\times [-\frac{1}{8},\frac{1}{8}]$, $K_R := \{\frac{1}{8}\}\times [-\frac{1}{8},\frac{1}{8}]$, $F = \partial S\cup K_L\cup K_R$. 
For $0<r_1<r_2$, we let $\mathcal{A}(z,r_1,r_2) := B(z,r_2)\setminus \overline{B(z,r_1)}$, i.e.~ the open annulus centered at $z$ with inner radius $r_1$ and outer radius $r_2$. For an annulus $\mathcal{A}(z,r_1,r_2)$ and a metric $d$, we set $\operatorname{circ}_d\mathcal{A}(z,r_1,r_2)$ to be its circuit length with respect to the metric $d$. We define a crossing of $\mathcal{A}(z,r_1,r_2)$ to be a path connecting the outer and inner circles of the annulus.

Let $h$ be a whole-plane GFF as defined in \cite[Chapter 6]{BerestyckiPowell}, normalized so that its
circle average over the unit circle vanishes, i.e.,
$h_1^c(0)=0$. 

Let $\psi\in C^\infty(\mathbb C;[0,1])$ be a radial function with $\psi|_{B(0,1/2)}\equiv 1$ and $\supp \psi \subset B(0,1)$. For $\varepsilon \in (0,1]$, we set
$$
p_t(z) := \frac{1}{2\pi t}e^{-\frac{|z|^2}{2t}},\quad k_\varepsilon(z) := \psi(z/\sqrt{\varepsilon})p_{\varepsilon^2/2}(z),\quad h_\varepsilon:= h*k_\varepsilon ,\quad m_\varepsilon:= \int_{\mathbb{C}}k_\varepsilon(z)dz.
$$
$k_\varepsilon$ is the localized and regularized heat kernel, and $h_\varepsilon$ is the localized heat-kernel mollification of the GFF, which is a.s.~smooth and whose value at $z$ depends only on $h|_{B(z,\sqrt{\varepsilon})}$. We can compute the covariance of the mollified GFF.

\begin{proposition}
\label{prop:mollified_cov}
There exist $\varepsilon_0,C>0$ such that for all
$\varepsilon\leq\varepsilon_0$ and $y,z\in S$:
\begin{enumerate}
    \item If $|y-z|>2\sqrt{\varepsilon}$, then
    \[
       \operatorname{Cov}(h_\varepsilon(y),h_\varepsilon(z))
    =-m_\varepsilon^2\log|y-z|.
    \]
    \item Uniformly in $z\in S$,
    \[
    \left|
    \operatorname{Var}(h_\varepsilon(z))
    -m_\varepsilon^2\log\varepsilon^{-1}
    \right|\leq C.
    \]
    In particular,
    \[
    \operatorname{Var}(h_\varepsilon(z))
    \leq\log\varepsilon^{-1}+C.
    \]
\end{enumerate}
\end{proposition}

\begin{proof}
\begin{enumerate}
    \item  The covariance kernel of the whole-plane GFF normalized
by $h_1^c(0)=0$ is
\[
G(x,y)=-\log|x-y|
+\log(|x|\vee1)+\log(|y|\vee1);
\]
see \cite[Section 2.2]{GM-local}.
Since $S\subset B(0,1)$ and $k_\varepsilon$
is supported in $B(0,\sqrt{\varepsilon})$,
for sufficiently small $\varepsilon$ the normalization
terms vanish on the supports of the translated mollifiers.

For $|y-z|>2\sqrt{\varepsilon}$, radiality of
$k_\varepsilon$ and the mean-value property for
harmonic functions give
\[
\begin{aligned}
\operatorname{Cov}(h_\varepsilon(y),h_\varepsilon(z))
&=-\iint k_\varepsilon(u)k_\varepsilon(v)
\log|y-z+u-v|\,du\,dv=-m_\varepsilon^2\log|y-z|.
\end{aligned}
\]

\item Set
$\widetilde k_\varepsilon(u)
:=\varepsilon^2k_\varepsilon(\varepsilon u)
=\psi(\sqrt{\varepsilon}u)p_{1/2}(u)$.
Changing variables yields
\[
\begin{aligned}
\operatorname{Var}(h_\varepsilon(z))
&=-\iint k_\varepsilon(u)k_\varepsilon(v)
\log|u-v|\,du\,dv\\
&=m_\varepsilon^2\log\varepsilon^{-1}
-\iint\widetilde k_\varepsilon(u)
\widetilde k_\varepsilon(v)
\log|u-v|\,du\,dv.
\end{aligned}
\]
The last integral is uniformly bounded since
$0\leq\widetilde k_\varepsilon\leq p_{1/2}$ and
\[
\iint p_{1/2}(u)p_{1/2}(v)
|\log|u-v||\,du\,dv<\infty.
\]
Finally, $m_\varepsilon\leq1$, which gives
the claimed upper bound.
\end{enumerate}
\end{proof}

We will also use the exact mollified GFF, $h_\varepsilon^*:=h*p_{\varepsilon^2/2}$ (which we also extend to distributions; if $f\in \mathcal{S}'(\mathbb{C})$, $f^*_\varepsilon:= f*p_{\varepsilon^2/2}$) and the circle average $h_\varepsilon^c$ for comparison.

A path in $U\subset \mathbb{C}$ is an absolutely continuous map $P:[0,1]\to U$ with Euclidean length
$$
\ell_E(P):=\int_0^1 |\dot P(t)|dt.
$$
For $f:\mathbb{R}^2\to \mathbb{R}$ a continuous function, define
$$
\ell(P;f) :=\int_0^1 e^{f(P(t))}|\dot P(t)|dt,\quad D(x,y;U,f):=\inf\{\ell(P;f) : P\text{ a path in } U\text{ from }x \text{ to } y\}.
$$
We extend this notion to arbitrary sets by 
$
D(K_1,K_2;U,f):=\inf_{x\in K_1,y\in K_2}D(x,y;U,f).
$

We focus on the case when $f$ is the random function $f=h_\varepsilon$; for $\xi\in \mathbb{R}$, we define the $(\xi,\varepsilon)$-LFPP length and distance as
$
\ell_{\xi}^\varepsilon(P) :=\ell(P;\xi h_\varepsilon),\, D_{\xi}^\varepsilon(x,y;U):=D(x,y;U,\xi h_\varepsilon),
$
and extend this notion to distance between sets as above.

Fix the points $x_0 = (-1/8,0)$ and $y_0 = (1/8,0)$. We endow $S$ with the LFPP metric, and we write $D_\xi^\varepsilon(x,y) = D_\xi^\varepsilon(x,y;S)$. For a dyadic $\varepsilon = 2^{-n}$ with $n\geq 2$, we consider the cells $Q_{a,b}^\varepsilon =
[a,a+\varepsilon)\times[b,b+\varepsilon)$
with $a,b\in(-1/4+\varepsilon\mathbb Z)
\cap[-1/4,1/4)$. For the cells adjacent to the top or right boundary
of $S$, we include the corresponding boundary edges
so that $\mathbf Q^\varepsilon$ is a disjoint Borel
partition of $S$. Note that for a fixed $\varepsilon = 2^{-n}$, we can partition $S$ into ${\varepsilon^{-2}}/{4}$ squares of the form $Q^\varepsilon_{a,b}$; denote such a partition $\mathbf{Q}^\varepsilon$. Let $z_{Q_{a,b}^\varepsilon}\in Q_{a,b}^\varepsilon$ be the center of the square $Q_{a,b}^\varepsilon$. For ease of notation, we will write $Q^\varepsilon$ for a generic square in $\mathbf{Q}^\varepsilon$. Finally, for a partition $\mathbf Q^\varepsilon$ of $S$ and a path $P$, let
$$
\Omega_{\varepsilon}(\mathbf Q^\varepsilon):= \max_{Q^\varepsilon\in\mathbf Q^\varepsilon }\operatorname{osc}_{\overline{Q^\varepsilon}} h_\varepsilon,\quad \ell_{Q^\varepsilon}(P):=\int_0^1 \mathbf 1_{Q^\varepsilon}(P(t))|\dot P(t)|dt.
$$

\begin{lemma}
\label{lemma:oscillation}
For the localized mollified GFF $h_\varepsilon$,
\[
\Omega_\varepsilon(\mathbf Q^\varepsilon)
=O_{\mathbb P}\left(
\sqrt{\log\varepsilon^{-1}}
\right)
=o_{\mathbb P}(\log\varepsilon^{-1}).
\]
\end{lemma}

\begin{proof}
Set $s_\varepsilon:=
\sup_{z\in S}|h_\varepsilon(z)-h_\varepsilon^*(z)|$,
and define
$
\Omega_\varepsilon^*(\mathbf Q^\varepsilon)
:=
\max_{Q\in\mathbf Q^\varepsilon}
\operatorname{osc}_{\overline Q}h_\varepsilon^*$. By \cite[Lemma 2.1]{DFGPS}, we have
$s_\varepsilon=o_{\mathbb P}(1)$. For every $Q\in\mathbf Q^\varepsilon$, the triangle
inequality gives
\[
\operatorname{osc}_{\overline Q}h_\varepsilon
\leq
\operatorname{osc}_{\overline Q}h_\varepsilon^*
+2s_\varepsilon.
\]
Taking the maximum over all cells and exchanging the
roles of $h_\varepsilon$ and $h_\varepsilon^*$ yields
\begin{equation}
    \label{eq:o_p_omega_omega_star}
\left|
\Omega_\varepsilon(\mathbf Q^\varepsilon)
-\Omega_\varepsilon^*(\mathbf Q^\varepsilon)
\right|
\leq 2s_\varepsilon=o_{\mathbb P}(1).
\end{equation}
It therefore suffices to establish the oscillation estimate
for the exact heat-kernel mollification $h_\varepsilon^*$.
By translation and scale invariance of the whole-plane GFF
and the scaling property of the heat kernel, for every $z\in S$,
\[
\left(h_\varepsilon^*(z+\varepsilon u)
-h_\varepsilon^*(z)\right)_{u\in\overline{B(0,2)}}
\overset{d}{=}
\left(h_1^*(u)-h_1^*(0)\right)_{u\in\overline{B(0,2)}}.
\]
The latter is a centered, almost surely continuous Gaussian
process on a compact set. Hence, by the Borell--TIS
inequality \cite[Theorem 2.1.1]{AdlerTaylor}, there exist
constants $C,c>0$ such that, uniformly in $z$ and $\varepsilon$,
\[
\mathbb P\left(
\sup_{u\in\overline{B(0,2)}}
|h_\varepsilon^*(z+\varepsilon u)-h_\varepsilon^*(z)|>t
\right)
\leq Ce^{-ct^2},\qquad t\geq1.
\]
Since $\overline{Q^\varepsilon}\subset
B(z_{Q^\varepsilon},2\varepsilon)$, the triangle inequality gives
\[
\operatorname{osc}_{\overline{Q^\varepsilon}}h_\varepsilon^*
\leq
2\sup_{x\in\overline{Q^\varepsilon}}
|h_\varepsilon^*(x)-h_\varepsilon^*(z_{Q^\varepsilon})|.
\]
Taking a union bound over the $O(\varepsilon^{-2})$ cells
in $\mathbf Q^\varepsilon$, we obtain
\[
\mathbb P\left(
\Omega_\varepsilon^*(\mathbf Q^\varepsilon)>2t
\right)
\leq C\varepsilon^{-2}e^{-ct^2}.
\]
Choosing $t=A\sqrt{\log\varepsilon^{-1}}$ with $A>0$
sufficiently large that $cA^2>2$, we have
\[
\mathbb P\left(
\Omega_\varepsilon^*(\mathbf Q^\varepsilon)
>2A\sqrt{\log\varepsilon^{-1}}
\right)
\leq C\varepsilon^{cA^2-2}
\xrightarrow{\varepsilon\to0}0.
\]
Consequently,
\[
\Omega_\varepsilon^*(\mathbf Q^\varepsilon)
=O_{\mathbb P}\left(\sqrt{\log\varepsilon^{-1}}\right),
\]
which together with \eqref{eq:o_p_omega_omega_star} yields
\[
\Omega_\varepsilon(\mathbf Q^\varepsilon)
=O_{\mathbb P}\left(\sqrt{\log\varepsilon^{-1}}\right)
=o_{\mathbb P}(\log\varepsilon^{-1}),
\]
as required.
\end{proof}

For $z\in S$ and $r>0$, we set
\begin{align*}
\mathsf{I}^\varepsilon_{z,r;\xi}&:=D_{\xi}^\varepsilon \left(\partial B\left(z,\frac{r}{2}\right),\partial B\left(z,\frac{5r}{8}\right);\overline{\mathcal{A}\left(z,\frac{r}{2},\frac{5r}{8}\right)}\right) \\\mathsf{O}^\varepsilon_{z,r;\xi}&:=\operatorname{circ}_{D_\xi^\varepsilon
\left(\cdot,\cdot;\mathcal A(z,3r/4,7r/8)\right)}\mathcal{A}\left(z,\frac{3r}{4},\frac{7r}{8}\right).
\end{align*}
We call the event $E_{z,r;\xi}^\varepsilon(c):=\{\mathsf{O}^\varepsilon_{z,r;\xi}<c\,\mathsf{I}^\varepsilon_{z,r;\xi}\}$ the \textit{blocking event}, as on $E_{z,r;\xi}^\varepsilon(c)$, if $c\leq 1$, it is ``cheaper'' to go around the annulus than into the inner circle, so the inner circle is ``blocked''. We also define for a continuous function $f:\mathbb{C}\to \mathbb{R}$, 
\begin{align*}
\mathsf{I}_{z,r;\xi}(f)&:=D \left(\partial B\left(z,\frac{r}{2}\right),\partial B\left(z,\frac{5r}{8}\right);\overline{\mathcal{A}\left(z,\frac{r}{2},\frac{5r}{8}\right)}, \xi f\right) \\\mathsf{O}_{z,r;\xi}(f)&:=\operatorname{circ}_{D\left(\cdot,\cdot;\mathcal{A}\left(z,\frac{3r}{4},\frac{7r}{8}\right), \xi f\right)}\mathcal{A}\left(z,\frac{3r}{4},\frac{7r}{8}\right),
\end{align*}
which are the same quantities as $\mathsf{I}^{\varepsilon}_{z,r;\xi}$ and $\mathsf{O}^{\varepsilon}_{z,r;\xi}$ but computed using $f$.
For $z\in S$, we set
$$
d_z:= \operatorname{dist}_E(z,F),\qquad r_j:=4^{-j}\frac{d_z}{2}.
$$
We call $r_j$ \textit{eligible} if $r_j\geq 64\sqrt{\varepsilon}$. The radii $r_j$ will be the geometrically decreasing radii we will employ to create multiple annuli around a point $z$. In this spirit, we set
$$
\mathsf{J}_{\xi}^\varepsilon(z):= \mathbf{1}\{\mathsf{O}^\varepsilon_{z,r_j;\xi}\geq \mathsf{I}^\varepsilon_{z,r_j;\xi}\text{ for every eligible }j\},
$$
and we set $\mathsf{J}_{\xi}^\varepsilon(z)=1$ if no radius is eligible. For a fixed partition of squares $\mathbf Q^\varepsilon$ of $S$, define
$$
\mathsf{B}_{c;\xi}^\varepsilon(\mathbf{Q}^\varepsilon):=\varepsilon \sum_{Q^\varepsilon\in \mathbf Q^\varepsilon} e^{-c h_\varepsilon \left(z_{Q^\varepsilon}\right)}\mathsf{J}_{\xi}^\varepsilon(z_{Q^\varepsilon}).
$$
Let $\mathcal{G}_{\xi}^{\varepsilon}$ be the set of $D^\varepsilon_\xi$ geodesics in $S$, and $\mathcal{G}_{\xi}^{\varepsilon;LR}$ be the set of $D^\varepsilon_\xi$ geodesics in $S$ starting in $K_L$ and ending in $K_R$. 

\section{Blocking circuits}

Throughout this section, fix $\varepsilon =2^{-n}$ for $n\geq 2$ and $\xi\in (0,\xi_2)$. Furthermore, $\varepsilon_0>0$ denotes a sufficiently
small deterministic constant, which may be decreased
from one result to the next. 

We begin with two-sided estimates on $\mathsf{I}_{z,r;\xi}^\varepsilon$ and $\mathsf{O}_{z,r;\xi}^\varepsilon$:

\begin{lemma} For $z\in S,r>0$ with $\overline{B(z,r)}\subset S$, there are almost surely finite strictly positive random variables $m^\varepsilon_\xi,M^\varepsilon_\xi $ so that
$$
m_\xi^\varepsilon\frac{r}{8}\leq \mathsf{I}_{z,r;\xi}^\varepsilon\leq M_\xi^\varepsilon \frac{r}{8},\quad m_\xi^\varepsilon\frac{3\pi r}{2}\leq \mathsf{O}_{z,r;\xi}^\varepsilon\leq M_\xi^\varepsilon \frac{3\pi r}{2}.
$$
\end{lemma}
\begin{proof}
    Set 
    $$
    m_\xi^\varepsilon := \inf_{x\in S}e^{\xi h_\varepsilon(x)}>0,\quad   M_\xi^\varepsilon := \sup_{x\in S}e^{\xi h_\varepsilon(x)}>0.
    $$
   It follows that for every absolutely continuous path $P \subset S$,
    $$
m_\xi^\varepsilon\ell_E(P)\leq \ell_{\xi}^\varepsilon(P)\leq M_\xi^\varepsilon\ell_E(P).
    $$
    Every crossing $P$ of
$\mathcal{A}(z,r/2,5r/8)$ satisfies
$\ell_E(P)\geq r/8$.
Moreover, a radial segment joining the two boundary
circles is a crossing of Euclidean length $r/8$.
This shows that
    $$
m_\xi^\varepsilon\frac{r}{8}\leq \mathsf{I}_{z,r;\xi}^\varepsilon\leq M_\xi^\varepsilon\frac{r}{8}.
    $$
    
    Now let $C$ be a loop in the annulus enclosing $z$; in particular, $C$ separates the two boundary circles of the annulus. Then $C$ meets every ray from $z$, as otherwise a radial segment would connect the two circles. Then the radial projection onto the inner boundary circle $\partial B(z, 3r/4)$, which we denote $\pi$, is $1$-Lipschitz and maps $C$ onto $\partial B(z, 3r/4)$ surjectively; this shows that
    $$
    \ell_E(C)\geq \ell_E(\pi\circ C)\geq \frac{3r}{4}\cdot 2\pi = \frac{3\pi r}{2},
    $$
    where the last inequality is just the arc length of $\partial B(z, 3r/4)$. To obtain an upper bound, notice that traversing the loop $\partial B(z, 3r/4+\delta)$ for all sufficiently small $\delta>0$ gives an upper bound on the circuit length; sending $\delta\downarrow 0$ gives
    $$
    m_\xi^\varepsilon\frac{3\pi r}{2}\leq \mathsf{O}_{z,r;\xi}^\varepsilon\leq M_\xi^\varepsilon\frac{3\pi r}{2},
    $$
    as claimed.
\end{proof}

We now provide an elementary bound for the total length of a geodesic inside a square $Q^\varepsilon$. 
\begin{lemma}
\label{lemma:ell_q_estimate}
    Let $P\in \mathcal{G}_{\xi}^\varepsilon$ and $Q^\varepsilon\in\mathbf{Q}^\varepsilon$. Then
    $$
    \ell_{Q^\varepsilon}(P)\leq \sqrt{2}\varepsilon e^{\xi \operatorname{osc}_{\overline{Q^\varepsilon}}h_\varepsilon}\mathbf1\{P([0,1])\cap \overline Q^\varepsilon\neq \emptyset\}.
    $$
\end{lemma}
\begin{proof}
    If $P$ does not meet $\overline{Q^\varepsilon}$, then $\ell_{Q^\varepsilon}(P)=0$. Otherwise, the set $T:=\{t:P(t)\in \overline Q^\varepsilon\}$ is compact and non-empty; set $t_-=\min T, t_+=\max T$. As $P$ is a geodesic, $\ell_\xi^\varepsilon(P|_{[t_-,t_+]})=D_{\xi}^\varepsilon(P(t_-),P(t_+))$. Furthermore, the line segment $[P(t_-),P(t_+)]$ lies in the convex set $\overline Q^\varepsilon\subset S$, and its length is bounded above by $\operatorname{diam} \overline{ Q^\varepsilon} = \sqrt{2}\varepsilon $, so $\ell_\xi^\varepsilon(P|_{[t_-,t_+]})\leq \sqrt{2}\varepsilon \sup_{\overline Q^\varepsilon}e^{\xi h_\varepsilon}$. On the other hand, $P^{-1}(Q^\varepsilon)\subset [t_-,t_+]$, so
    $$\ell_\xi^\varepsilon(P|_{[t_-,t_+]})=\int_{t_-}^{t_+}e^{\xi h_\varepsilon (P(u))}|\dot P(u)|du\geq \int_{u\in P^{-1}(Q^\varepsilon)}e^{\xi h_\varepsilon (P(u))}|\dot P(u)|du\geq \ell_{Q^\varepsilon}(P)\inf_{\overline{Q}^\varepsilon} e^{\xi h_\varepsilon}.
    $$
    Combining these estimates and recalling that this only applies if $P$ intersects $\overline{Q}^\varepsilon$, we obtain
    $$
    \ell_{Q^\varepsilon}(P)\leq \sqrt{2}\varepsilon \frac{\sup_{\overline Q^\varepsilon}e^{\xi h_\varepsilon}}{\inf_{\overline Q^\varepsilon}e^{\xi h_\varepsilon}}\mathbf1\{P([0,1])\cap \overline Q^\varepsilon\neq \emptyset\}= \sqrt{2}\varepsilon e^{\xi \operatorname{osc}_{\overline{Q^\varepsilon}}h_\varepsilon }\mathbf1\{P([0,1])\cap \overline Q^\varepsilon\neq \emptyset\},
    $$
    as required.
\end{proof}

One can also derive a sufficient condition that prevents geodesics from being crossings.

\begin{lemma}
\label{lemma:geodesics_not_crossings}
    Let $z\in S,r>0$ with $\overline{B(z,r)}\subset S$ and let $\mathsf{O}_{z,r;\xi}^\varepsilon<\mathsf{I}_{z,r;\xi}^\varepsilon$. Then no $P\in \mathcal{G}_{\xi}^\varepsilon$ with $\min(|P(0)-z|,|P(1)-z|)\geq r$ meets $\overline{B(z,r/2)}$.
\end{lemma}

\begin{figure}[htbp]
\centering
\begin{tikzpicture}[
    scale=4,
    >=stealth,
    line cap=round,
    line join=round,
    font=\small
]

    \colorlet{innercol}{red!70!black}
    \colorlet{outercol}{blue!70!black}
    \colorlet{shortcutcol}{green!45!black}

    \fill[red!12,even odd rule]
        (0,0) circle (0.625)
        (0,0) circle (0.5);

    \fill[blue!12,even odd rule]
        (0,0) circle (0.875)
        (0,0) circle (0.75);

    \foreach \r in {0.5,0.625,0.75,0.875}{
        \draw[gray!65,thin]
            (0,0) circle (\r);
    }

    \draw[gray,dashed,thin]
        (0,0) circle (1);

    \draw[outercol,thick]
        plot[
            domain=0:360,
            samples=361,
            variable=\t
        ]
        ({(0.8125
            +0.021*sin(13*\t)
            +0.014*sin(29*\t)
            +0.010*sin(43*\t))*cos(\t)},
         {(0.8125
            +0.021*sin(13*\t)
            +0.014*sin(29*\t)
            +0.010*sin(43*\t))*sin(\t)})
        -- cycle;

    \coordinate (x) at (-0.8125,0);
    \coordinate (y) at (0.8125,0);
    \coordinate (start) at (-1.35,-0.10);
    \coordinate (end) at (1.35,0.12);

    \draw[black,thick]
        (start)
        -- (-1.29,-0.06)
        -- (-1.24,-0.12)
        -- (-1.19,0.02)
        -- (-1.14,-0.01)
        -- (-1.08,0.07)
        -- (-1.01,-0.04)
        -- (-0.96,0.04)
        -- (-0.90,-0.03)
        -- (x);

    \draw[innercol,thick,dashed]
        (x)
        -- (-0.73,-0.06)
        -- (-0.75,-0.15)
        -- (-0.62,-0.12)
        -- (-0.58,-0.28)
        -- (-0.48,-0.23)
        -- (-0.41,-0.39)
        -- (-0.30,-0.31)
        -- (-0.21,-0.40)
        -- (-0.14,-0.22)
        -- (-0.05,-0.30)
        -- (0.03,-0.15)
        -- (0.12,-0.25)
        -- (0.21,-0.12)
        -- (0.30,-0.18)
        -- (0.36,-0.05)
        -- (0.46,-0.12)
        -- (0.52,0.02)
        -- (0.60,-0.05)
        -- (0.69,0.06)
        -- (y);

    \draw[black,thick]
        (y)
        -- (0.90,-0.06)
        -- (0.95,0.07)
        -- (1.04,0.04)
        -- (1.09,0.14)
        -- (1.16,0.09)
        -- (1.23,0.18)
        -- (end);

    \draw[shortcutcol,line width=1.5pt]
        plot[
            domain=180:0,
            samples=181,
            variable=\t
        ]
        ({(0.8125
            +0.021*sin(13*\t)
            +0.014*sin(29*\t)
            +0.010*sin(43*\t))*cos(\t)},
         {(0.8125
            +0.021*sin(13*\t)
            +0.014*sin(29*\t)
            +0.010*sin(43*\t))*sin(\t)});

    \fill (0,0) circle (0.009)
        node[above right] {$z$};

    \fill (x) circle (0.012)
        node[above left, xshift=10pt] {$x$};

    \fill (y) circle (0.012)
        node[above right, xshift=-10pt] {$y$};

    \fill (start) circle (0.012)
        node[left] {$P(0)$};

    \fill (end) circle (0.012)
        node[right] {$P(1)$};

    \node[
        outercol,
        align=center,
        anchor=east
    ] (outerlabel) at (-0.85,1.04)
        {Outer annulus\\
        $\mathcal A(z,\frac{3r}{4},\frac{7r}{8})$};

    \draw[outercol,thin,->]
        (outerlabel.south east) -- (140:0.85);

    \node[
        innercol,
        align=center,
        anchor=east
    ] (innerlabel) at (-0.85,-0.88)
        {Inner annulus\\
        $\mathcal A(z,\frac r2,\frac{5r}{8})$};

    \draw[innercol,thin,->]
        (innerlabel.east) -- (225:0.56);

    \node[shortcutcol,align=center]
        at (0.25,1.06)
        {Shorter path $C_{xy}$};

    \node[innercol,font=\scriptsize]
        at (-0.2,-0.15)
        {Original $P$};

    \node[outercol] (circuitlabel)
        at (1.04,-0.75) {$C$};

    \draw[outercol,thin,->]
        (circuitlabel.west) -- (-35:0.8125);


\end{tikzpicture}
\caption{Illustration of the blocking argument.
The LFPP length of the circuit $C$ in the outer
annulus is strictly smaller than that of any
crossing of the inner annulus. Consequently, an
excursion into the inner disk can be replaced
by the shorter path $C_{xy}$, contradicting
geodesic minimality.}
\label{fig:blocking_circuit}
\end{figure}
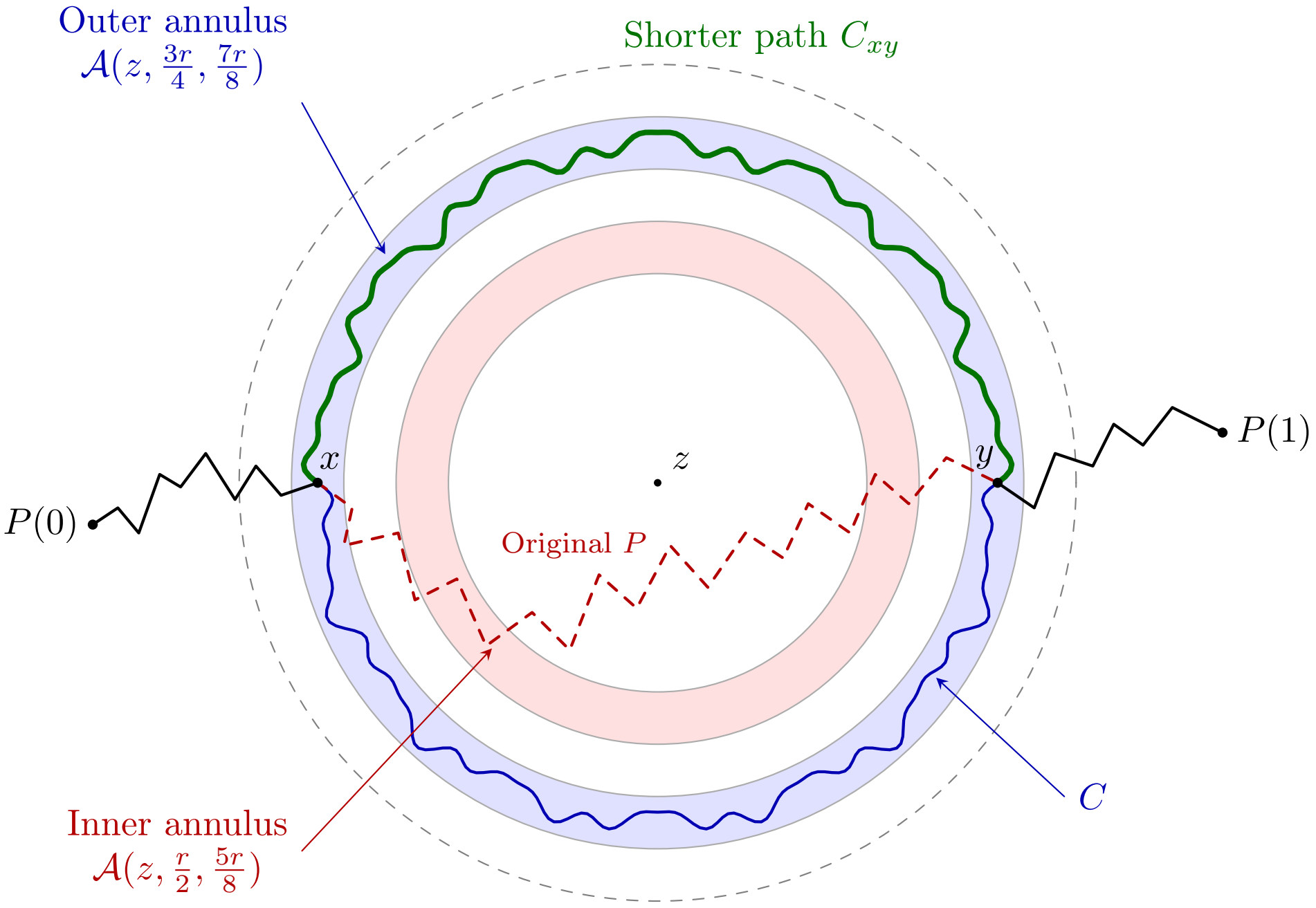

\begin{proof}
    Since $\mathsf{O}_{z,r;\xi}^\varepsilon<\mathsf{I}_{z,r;\xi}^\varepsilon$, there is a closed path $C:[0,1]\to \mathcal{A}(z,3r/4, 7r/8)$ separating $\partial B(z,3r/4)$ from $\partial B(z,7r/8)$ with $\ell_{\xi}^\varepsilon(C)<\mathsf{I}_{z,r;\xi}^\varepsilon$. 
Since $C$ surrounds $z$ and is contained in
$\mathcal A(z,3r/4,7r/8)$, every continuous path
from $\overline{B(z,r/2)}$ to
$\mathbb C\setminus B(z,r)$ must intersect $C$.

    Suppose that $P\in \mathcal{G}_\xi^\varepsilon$ with 
    $
 (|P(0)-z|\wedge|P(1)-z|)\geq r$ meets $\overline{B(z,r/2)}$. Let $$\tau_1:=\inf\{t: |P(t)-z|\leq r/2\},\quad\tau_2 := \sup\{t: |P(t)-z|\leq r/2\}.
    $$ 
    Note that $0<\tau_1\leq\tau_2<1$. Since $P(0)\notin B(z,r)$ and
$P(\tau_1)\in\overline{B(z,r/2)}$,
the separation property of $C$ implies that
$P|_{[0,\tau_1]}$ intersects $C$.
Likewise, $P|_{[\tau_2,1]}$ intersects $C$.
Let
\[
T:=\inf\{t\geq\tau_2:P(t)\in C\},
\qquad
s:=\sup \{t\leq\tau_1:P(t)\in C\}.
\]
Then $s<\tau_1\leq\tau_2<T$.

    Since $|P(s)-z|>3r/4>5r/8$ and $|P(\tau_1)-z|=r/2$, there is a last time $\sigma \in [s,\tau_1]$ so that $|P(\sigma)-z|=5r/8$, and $P|_{[\sigma,\tau_1]}$ is a path in $\overline{\mathcal{A}(z,r/2,5r/8})$ joining the two boundaries of the annulus. Hence
    $$
\ell_{\xi}^\varepsilon(P|_{[s,T]})\geq \ell_{\xi}^\varepsilon(P|_{[\sigma,\tau_1]})\geq \mathsf{I}_{z,r;\xi}^\varepsilon>\ell_{\xi}^\varepsilon(C).
    $$
    Set $x=P(s),y=P(T)\in C$, and choose $t_x,t_y\in [0,1]$ so that $C(t_x) =x,C(t_y) = y$. The segment $C_{xy}\subseteq C$ between $t_x$ and $t_y$ satisfies $\ell_{\xi}^\varepsilon(C_{xy})\leq \ell_{\xi}^\varepsilon(C)\leq \ell_{\xi}^\varepsilon(P|_{[s,T]})$. But then the path
$P':=P|_{[0,s]}\cdot C_{xy}\cdot P|_{[T,1]}$,
illustrated in \Cref{fig:blocking_circuit},
is a path in $S$ joining $P(0)$ to $P(1)$
with $\ell_\xi^\varepsilon(P')<
\ell_\xi^\varepsilon(P)$, a contradiction.
\end{proof}

We show that squares visited by a left-right geodesic cannot have a blocking circuit at any eligible scale:

\begin{lemma}
\label{lemma:visited_have_J1}
    Let $P\in \mathcal{G}_{\xi}^{\varepsilon; LR}$ and $Q^\varepsilon$ be a square of side length $\varepsilon$ that is visited by $P$, i.e.~$P([0,1])\cap \overline{Q}^\varepsilon\neq \emptyset$. Then $\mathsf{J}_{\xi}^\varepsilon(z_{Q^\varepsilon})=1$.
\end{lemma}

\begin{proof}
    Let $z =z_{Q^\varepsilon} $ and $r_j = 4^{-j}\frac{\operatorname{dist}_E(z,F)}{2}$ be eligible. Then $\overline{Q}^\varepsilon\subset \overline{B(z,\varepsilon/\sqrt 2)}\subset \overline{B(z,r_j/2)}$, as $r_j$ is eligible. As $P(0),P(1)\in F$, $\min(|P(0)-z|,|P(1)-z|)\geq \operatorname{dist}_E(z,F)>r_j$, showing that $\overline{B(z,r_j)}\subset B(z,\operatorname{dist}_E(z,F))\subset S$.

    Now if $\mathsf{O}_{z,r_j;\xi}^\varepsilon<\mathsf{I}_{z,r_j;\xi}^\varepsilon$ held for some eligible $r_j$, \Cref{lemma:geodesics_not_crossings} would imply $P$ would have to avoid $\overline{B(z,r_j/2)}\supset \overline{Q^\varepsilon}$, a contradiction. Hence $\mathsf{O}_{z,r_j;\xi}^\varepsilon\geq\mathsf{I}_{z,r_j;\xi}^\varepsilon$ for all eligible $j$, and so $\mathsf{J}_{\xi}^\varepsilon(z_{Q^\varepsilon})=1$.
\end{proof}
The estimates above can be translated into a quantitative bound on $Z_c^\varepsilon(P)$ for $P$ a left-right geodesic.
    \begin{proposition}
    \label{prop:Z_c_bound}
        Fix $c>0$ and $\mathbf{Q}^\varepsilon$ a partition by squares of side length $\varepsilon$ of $S$. Then for $P\in \mathcal{G}_{\xi}^{\varepsilon;LR}$, $$Z_{c}^\varepsilon(P)\leq \sqrt{2}e^{(c+\xi)\Omega_\varepsilon(\mathbf{Q}^\varepsilon)}\mathsf{B}_{c;\xi}^\varepsilon(\mathbf{Q}^\varepsilon).$$
    \end{proposition}
    \begin{proof}
        As $\mathbf{Q}^\varepsilon$ is a partition of $S$,
        $$
        Z_{c}^\varepsilon(P)=\sum_{Q^\varepsilon\in \mathbf{Q}^\varepsilon}\int_{P\cap Q^\varepsilon}e^{-ch_\varepsilon}ds\leq \sum_{Q^\varepsilon\in \mathbf{Q}^\varepsilon}\ell_{Q^\varepsilon}(P)\sup_{\overline{Q^\varepsilon}}e^{-ch_\varepsilon}.
        $$
        Now we recall our definition of $\Omega_\varepsilon(\mathbf{Q}^\varepsilon)$ to arrive at
        \begin{align*}Z_{c}^\varepsilon(P)&\leq e^{c\Omega_\varepsilon(\mathbf{Q}^\varepsilon)}\sum_{Q^\varepsilon\in \mathbf{Q}^\varepsilon}\ell_{Q^\varepsilon}(P)e^{-ch_\varepsilon\left(z_{Q^\varepsilon}\right)}\\&\leq \sqrt{2} e^{c\Omega_\varepsilon(\mathbf{Q}^\varepsilon)}\varepsilon\sum_{Q^\varepsilon\in \mathbf{Q}^\varepsilon} e^{\xi \operatorname{osc}_{\overline{Q^\varepsilon}}h_\varepsilon-ch_\varepsilon\left(z_{Q^\varepsilon}\right)}\mathbf1\{P([0,1])\cap \overline Q^\varepsilon\neq \emptyset\}\\&\leq \sqrt{2} e^{(c+\xi)\Omega_\varepsilon(\mathbf{Q}^\varepsilon)}\varepsilon\sum_{Q^\varepsilon\in \mathbf{Q}^\varepsilon} e^{-ch_\varepsilon\left(z_{Q^\varepsilon}\right)} \mathbf1\{P([0,1])\cap \overline Q^\varepsilon\neq \emptyset\}\\&\leq \sqrt{2} e^{(c+\xi)\Omega_\varepsilon(\mathbf{Q}^\varepsilon)}\varepsilon\sum_{Q^\varepsilon\in \mathbf{Q}^\varepsilon} e^{-ch_\varepsilon\left(z_{Q^\varepsilon}\right)} \mathsf{J}^\varepsilon_\xi (z_{Q^\varepsilon})\\
           &=\sqrt{2} e^{(c+\xi)\Omega_\varepsilon(\mathbf{Q}^\varepsilon)}\mathsf{B}_{c;\xi}^\varepsilon(\mathbf{Q}^\varepsilon),
        \end{align*}
        where we have used \Cref{lemma:ell_q_estimate} and \Cref{lemma:visited_have_J1}.
\end{proof}

The following one-scale estimate appears in the proof of
\cite[Section~4]{FG}. We include a proof for the circuit and crossing conventions
used here.
        
\begin{lemma}
\label{lemma:lower_bd_M}
Let $\xi\in(0,\xi_2).$ There exist uniform constants $M$ and $\e_0$ depending only on $\xi,\psi$ such that for every $0 < \e <\e_0,$ $z \in S,$ and $\e<r \leq 1$ with $B(z,r)\subset S$ we have
\[
\mathbb{P}(\mathsf O_{z,r;\xi}^\e \leq M \mathsf I_{z,r;\xi}^\e) \geq \frac{3}{4}
\]
\end{lemma}
\begin{proof}
\textit{Step 1: Reduction to $B(0,1)$} Fix $z\in S,r>\varepsilon$ and set $\varepsilon'=\varepsilon/r$. Set $h^{z,r}(v):= h(z+rv)-h_r^c(z)$, which satisfies $h^{z,r}\stackrel{d}{=}h$. Observing that
\begin{align*}
h_\varepsilon^*(z+rv)&=\int_{\mathbb C}h(z+rv-y)p_{\varepsilon^2/2}(y)dy=\int_{\mathbb C}h(z+r(v-u))p_{(\varepsilon')^2/2}(u)du
\\
&= \int_{\mathbb C}(h^{z,r}(v-u)+h_r^c(z))p_{(\varepsilon')^2/2}(u)du = (h^{z,r})^*_{\varepsilon'}(v)+ h_r^c(z),
\end{align*}
then for a path $P\subset B(z,r)$, defining $\widetilde P(t)=(P(t)-z)/r$, we have
$$
\ell(P;\xi h^*_\varepsilon)=\int_0^1 e^{\xi h^*_\varepsilon(P(t))}|\dot P(t)|dt=re^{\xi h_r^c(z)}\int_0^1 e^{\xi (h^{z,r})^*_{\varepsilon'}(\widetilde{P}(t))}|\dot{\widetilde {P}}(t)|dt =re^{\xi h_r^c(z)} \ell(\tilde P; \xi (h^{z,r})^*_{\varepsilon'}).
$$
This shows that
$$
\mathsf{O}_{z,r;\xi}(h^*_\varepsilon) = re^{\xi h_r^c(z)}\mathsf{O}_{0,1;\xi}((h^{z,r})^*_{\varepsilon'}),\quad \mathsf{I}_{z,r;\xi}(h^*_\varepsilon) = re^{\xi h_r^c(z)}\mathsf{I}_{0,1;\xi}((h^{z,r})^*_{\varepsilon'}),
$$
and so
\begin{equation}
    \label{eq:scale_inv_dist}
\frac{\mathsf{O}_{z,r;\xi}(h^*_\varepsilon)}{\mathsf{I}_{z,r;\xi}(h^*_\varepsilon)}=\frac{\mathsf{O}_{0,1;\xi}((h^{z,r})^*_{\varepsilon'})}{\mathsf{I}_{0,1;\xi}((h^{z,r})^*_{\varepsilon'})}\stackrel{d}{=}\frac{\mathsf{O}_{0,1;\xi}(h^*_{\varepsilon'})}{\mathsf{I}_{0,1;\xi}(h^*_{\varepsilon'})},
\end{equation}
as $h^{z,r}\stackrel{d}= h$, so it suffices to consider the unit ball $B(0,1)$.

\textit{Step 2: Tightness of the ratio.} We show that $\exists C_*>0$ such that
$$
\mathbb P\left(\frac{\mathsf{O}_{0,1;\xi}(h^*_{\varepsilon'})}{\mathsf{I}_{0,1;\xi}(h^*_{\varepsilon'})} \leq C_*\right)\geq \frac{7}{8},
$$
uniformly over $\varepsilon'\in (0,1)$. Let $a_{\varepsilon'}$ be the scaling factor in \cite[Proposition 4.1]{DG20b} for LFPP at mollification scale $\varepsilon'$. We will show that
$$
\mathsf{I}_{0,1;\xi}(h^*_{\varepsilon'})\geq C_1^{-1}a_{\varepsilon'}\qquad \text{and} \qquad \mathsf{O}_{0,1;\xi}(h^*_{\varepsilon'})\leq C_2a_{\varepsilon'},
$$
with sufficiently high probability. We begin by bounding $\mathsf{I}_{0,1;\xi}(h^*_{\varepsilon'})$ from below.

\textit{Crossings:} Recall that $\mathsf{I}_{0,1;\xi}(h^*_{\varepsilon'})$ is the minimum LFPP length of a crossing of the closed annulus $\overline{\mathcal{A}(0,1/2,5/8)}$. Set $K_{in}:= \partial B(0,1/2)$ and $K_{out}:= \partial B(0,5/8)$ the inner and outer boundaries of the closed annulus. We have that
$$
\mathsf{I}_{0,1;\xi}(h^*_{\varepsilon'})\geq D( K_{in}, K_{out};\mathbb C, \xi h^*_{\varepsilon'}),
$$
as the infimum on the RHS is taken over a larger collection of paths, namely those that are allowed to leave the annulus. By \cite[Proposition 4.1]{DG20b}, the family
$$
\left\{\frac{a_{\varepsilon'}}{D(K_{in}, K_{out};\mathbb C, \xi h^*_{\varepsilon'})}:\varepsilon'\in (0,1)\right\}
$$
is tight, and so there exists $C_1>0$ independent of $\varepsilon'$ so that
$$
\mathbb{P}\left(D(K_{in}, K_{out};\mathbb C, \xi h^*_{\varepsilon'})\geq \frac{a_{\varepsilon'}}{C_1}\right)\geq \frac{15}{16},
$$
showing that
\begin{equation}
    \label{eq:I_star_lw_bd}
\mathbb{P}\left(\mathsf{I}_{0,1;\xi}(h^*_{\varepsilon'})\geq\frac{a_{\varepsilon'}}{C_1}\right)\geq\frac{15}{16}.
\end{equation}

\textit{Circuits:} Let $\mathcal{A}:= \mathcal{A}(0,3/4,7/8)$ and define the points $u=(13/16,0), v=(-13/16,0)$. We define the slit annuli $U_\pm\subset \mathcal{A}$ as
\begin{align*}
U_+&=\{re^{i\theta}: r\in (3/4, 7/8),\theta \in [0,2\pi)\setminus\{3\pi/2\}\},\\
U_-&=\{re^{i\theta}: r\in (3/4, 7/8),\theta  \in [0,2\pi)\setminus\{\pi/2\}\}.
\end{align*}
Note that $U_\pm\subset \mathcal{A} $. For $\varepsilon' \in (0,1)$, we define $d_\pm^{\varepsilon'}=D(u,v;U_{\pm},\xi h_{\varepsilon'}^*).$ We claim that, almost surely,
\begin{equation}
    \label{eq:bound_o_dists}
\mathsf{O}_{0,1;\xi}(h^*_{\varepsilon'})\leq d_+^{\varepsilon'}+d_-^{\varepsilon'}.
\end{equation}
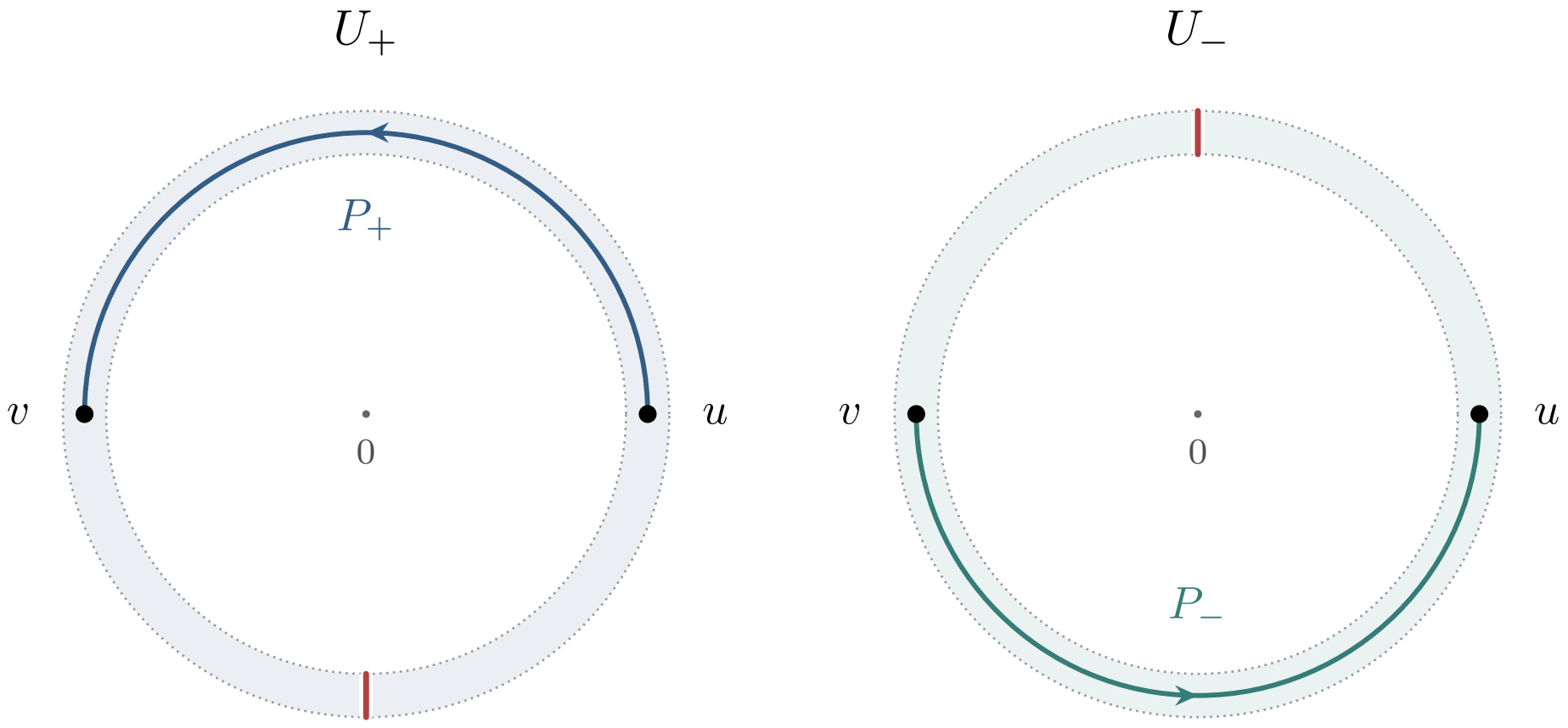
\begin{figure}[htbp]
\centering

\definecolor{annulusblue}{HTML}{345D85}
\definecolor{annulusteal}{HTML}{367D78}
\definecolor{slitred}{HTML}{B34040}

\begin{tikzpicture}[
    scale=2.7,
    font=\small,
    endpoint/.style={
        circle,
        fill=black,
        inner sep=1.4pt
    },
    boundary/.style={
        black!40,
        densely dotted,
        line width=0.5pt
    },
    slit/.style={
        slitred,
        line width=1.3pt,
        line cap=round
    },
    directed path/.style={
        line width=1.1pt,
        postaction={decorate},
        decoration={
            markings,
            mark=at position 0.5 with {
                \arrow{Stealth[length=5pt,width=4.5pt]}
            }
        }
    }
]

\foreach \offset/\signlabel/\cutangle/\startangle/\endangle/\midangle/\pathcolor in {%
    0/+/270/0/180/90/annulusblue,%
    2.4/-/90/180/360/270/annulusteal%
}{
    \begin{scope}[shift={(\offset,0)}]

        \fill[\pathcolor!10,even odd rule]
            (0,0) circle (0.875)
            (0,0) circle (0.75);

        \draw[boundary] (0,0) circle (0.875);
        \draw[boundary] (0,0) circle (0.75);

        \draw[white,line width=3pt]
            (\cutangle:0.75) -- (\cutangle:0.875);
        \draw[slit]
            (\cutangle:0.75) -- (\cutangle:0.875);

        \draw[\pathcolor,directed path]
            (\startangle:0.8125)
            arc[
                start angle=\startangle,
                end angle=\endangle,
                radius=0.8125
            ];

        \node[text=\pathcolor]
            at (\midangle:0.56) {$P_{\signlabel}$};

        \node[endpoint] at (0.8125,0) {};
        \node[endpoint] at (-0.8125,0) {};

        \node[anchor=west] at (0.92,0) {$u$};
        \node[anchor=east] at (-0.92,0) {$v$};

        \fill[black!60] (0,0) circle (0.011);
        \node[below=2pt,font=\scriptsize,text=black!70]
            at (0,0) {$0$};

        \node[font=\normalsize]
            at (0,1.10) {$U_{\signlabel}$};

    \end{scope}
}

\end{tikzpicture}

\caption{The slit annuli $U_+$ and $U_-$ and the corresponding
paths $P_+$ and $P_-$ joining $u$ and $v$. The red segments indicate the slits of the annuli.}
\label{fig:slit_annuli}
\end{figure}
To show this, note that $d_\pm^{\varepsilon'}$ are almost surely finite as the upper and lower semicircles of radius $13/16$ have finite length and join $u$ to $v$ through $U_+$ and $U_-$ respectively. For a fixed $t>0$, there exist paths $P_+\subset U_+$ and $P_-\subset U_-$ joining $u$ to $v$ and $v$ to $u$ respectively such that
$$
\ell(P_+;\xi h_{\varepsilon'}^*)\leq d_+^{\varepsilon'}+t,\qquad \ell(P_-;\xi h_{\varepsilon'}^*)\leq d_-^{\varepsilon'}+t,
$$
and let $C=P_+P_-$ be their concatenation, which is a closed circuit contained in $\mathcal{A}$. This shows that
$$
\mathsf{O}_{0,1;\xi}(h^*_{\varepsilon'})\leq\ell(C;\xi h_{\varepsilon'}^*) \leq d_+^{\varepsilon'}+d_-^{\varepsilon'}+2t,
$$
and taking $t\to 0$ yields \eqref{eq:bound_o_dists}. We now apply \cite[Proposition 4.1]{DG20b} with $K_1 =\{u\}$, $K_2=\{v\}$ first in $U_+$ and then in $U_-$ to conclude that the families
$
\{d_{+}^{\varepsilon'}/a_{\varepsilon'}\}_{\varepsilon'\in (0,1)}$ and $\{d_{-}^{\varepsilon'}/a_{\varepsilon'}\}_{\varepsilon'\in (0,1)}$ are tight; thus there exists $C_2>0$ such that, simultaneously,
$$
\sup_{\varepsilon'\in (0,1)}\mathbb{P}(d_\pm^{\varepsilon'}>C_2a_{\varepsilon'}/2)\leq \frac{1}{32}.
$$
By applying \eqref{eq:bound_o_dists}, we obtain
\begin{equation}
    \label{eq:O_star_up_bd}
\mathbb{P}\left(\mathsf{O}_{0,1;\xi}(h^*_{\varepsilon'})\leq  C_2a_{\varepsilon'}\right)\geq \frac{15}{16}.
\end{equation}
Combining \eqref{eq:I_star_lw_bd} with \eqref{eq:O_star_up_bd} we obtain that, with probability $\geq 7/8$, both
$$
\mathsf{I}_{0,1;\xi}(h^*_{\varepsilon'})\geq a_{\varepsilon'}/C_1\qquad \text{and} \qquad \mathsf{O}_{0,1;\xi}(h^*_{\varepsilon'})\leq C_2 a_{\varepsilon'}
$$
hold, and thus on these events, we have that
$$
\frac{\mathsf{O}_{0,1;\xi}(h^*_{\varepsilon'})}{\mathsf{I}_{0,1;\xi}(h^*_{\varepsilon'})}\leq \frac{C_2a_{\varepsilon'}}{a_{\varepsilon'}/C_1} = C_1C_2=:C_{*},
$$
and so we conclude that
$$
\mathbb{P}({\mathsf{O}_{0,1;\xi}(h^*_{\varepsilon'})}\leq C_*{\mathsf{I}_{0,1;\xi}(h^*_{\varepsilon'})})\geq \frac{7}{8}.
$$
By \eqref{eq:scale_inv_dist}, we obtain that $\exists C_*=C_*(\xi)>0$ so that, $\forall \varepsilon \in (0,1),\forall z\in S,\forall r\in (\varepsilon,1]$ with $B(z,r)\subseteq S$,
\begin{equation}
\label{eq:star_comparisons}
\mathbb P\left({\mathsf{O}_{z,r;\xi}(h^*_\varepsilon)}\leq C_*{\mathsf{I}_{z,r;\xi}(h^*_\varepsilon)}\right)\geq \frac{7}{8}.
\end{equation}

\textit{Step 3: Transfer to compactly mollified GFF.} We now transfer our result to $h_\varepsilon$, the compactly mollified GFF. By \cite[Lemma 2.1]{DFGPS}, 
$$
s_\varepsilon:= \sup_{x\in S}|h_\varepsilon^*(x)-h_\varepsilon(x)|\xrightarrow{\mathbb P}0.
$$
In particular, there is $\varepsilon_0$ so that $\forall \varepsilon\in (0,\varepsilon_0]$,
\begin{equation}
    \label{eq:s_eps_bd}
\mathbb{P}\left(s_\varepsilon\leq \frac{\log 2}{2\xi}\right)\geq \frac{7}{8}.
\end{equation}
Comparing $h_\varepsilon$ with $h_\varepsilon^*$ gives that
$$
e^{-\xi s_\varepsilon}e^{\xi h_\varepsilon^*(x)}\leq e^{\xi h_\varepsilon(x)}\leq e^{\xi s_\varepsilon}e^{\xi h_\varepsilon^*(x)},
$$
which after integrating along a path $P\subset S$ yields
$$
e^{-\xi s_\varepsilon}\ell(P;\xi h_\varepsilon^*)\leq \ell_{\xi}^\varepsilon(P)\leq e^{\xi s_\varepsilon}\ell(P;\xi h_\varepsilon^*).
$$
Taking $P$ to be a crossing or a circuit and taking infima gives
$$
{\mathsf{O}_{z,r;\xi}^\varepsilon}\leq e^{\xi s_\varepsilon}{\mathsf{O}_{z,r;\xi}(h^*_\varepsilon)},\qquad {\mathsf{I}_{z,r;\xi}^\varepsilon}\geq e^{-\xi s_\varepsilon}{\mathsf{I}_{z,r;\xi}(h^*_\varepsilon)},
$$
and consequently
$$
\frac{\mathsf{O}_{z,r;\xi}^\varepsilon}{\mathsf{I}_{z,r;\xi}^\varepsilon}\leq e^{2\xi s_\varepsilon}\frac{{\mathsf{O}_{z,r;\xi}(h^*_\varepsilon)}}{{\mathsf{I}_{z,r;\xi}(h^*_\varepsilon)}}.
$$
On the event of \eqref{eq:s_eps_bd}, $e^{2\xi s_\varepsilon}\leq 2$, and thus
$$
\frac{\mathsf{O}_{z,r;\xi}^\varepsilon}{\mathsf{I}_{z,r;\xi}^\varepsilon}\leq 2\frac{{\mathsf{O}_{z,r;\xi}(h^*_\varepsilon)}}{{\mathsf{I}_{z,r;\xi}(h^*_\varepsilon)}}.
$$
Intersecting the event in \eqref{eq:star_comparisons} with the event in \eqref{eq:s_eps_bd} gives that with probability $\geq 3/4$,
$$
{{\mathsf{O}_{z,r;\xi}^\varepsilon}}\leq 2C_*{{\mathsf{I}_{z,r;\xi}^\varepsilon}}.
$$
Setting $M:= 1\vee 2C_*$ we conclude that
$$
\mathbb{P}\left({{\mathsf{O}_{z,r;\xi}^\varepsilon}}\leq M{{\mathsf{I}_{z,r;\xi}^\varepsilon}}\right)\geq \frac{3}{4},
$$
as claimed.
\end{proof}

We now extend this to a lower bound on the probability of there being a cheap circuit, up to a multiplicative constant.

\begin{proposition}
\label{prop:lower_bd_all_c}
    Fix $c>0$, $\xi\in (0,\xi_2)$, and let $M,\varepsilon_0$ be as in \Cref{lemma:lower_bd_M}. Then, possibly after decreasing $\varepsilon_0$, there exists $p(c)\in (0,1)$ such that for all $\varepsilon < \varepsilon_0$, all $z\in S$, all $r\in [64\sqrt{\varepsilon},1]$ with $\overline{B(z,r)}\subset S$,
    $$
    \mathbb P(\mathsf{O}_{z,r;\xi}^\varepsilon< c \mathsf{I}^\varepsilon_{z,r;\xi})\geq p(c).
    $$
\end{proposition}
\begin{proof}
    Let $\phi\in C_c^\infty(\mathbb{C},[0,1])$ with $\phi \equiv 1$ on $B(0, \frac{21}{32})$ and $\supp \phi\subset B(0,\frac{23}{32})$. We set $\phi_{z,r}(y)=\phi((y-z)/r)$, and
    $$
    K_c := \left(\frac{2}{\xi}\log \frac{2M}{c}\right)\vee 0,\quad f(x):= K_c\phi_{z,r}(x).
    $$
    Then $\supp f\subset B(z,\frac{23}{32}r)\subset S\subset \mathbb D$. Replacing $h$ by $h+f$ changes $h_\varepsilon$ to $h_\varepsilon + f*k_\varepsilon$, and $f*k_\varepsilon\equiv K_cm_\varepsilon$ on $\overline{\mathcal{A}(z,\frac{r}{2},\frac{5r}{8})}$, as $\phi_{z,r}\equiv 1$ on $B(z,\frac{21}{32}r)\supset B(y,\sqrt{\varepsilon})$ for $|y-z|\leq \frac{5}{8}r $ by our choice of $r$. Furthermore, $f*k_\varepsilon \equiv 0$ on $\mathcal{A}(z,\frac{3r}{4},\frac{7r}{8})$, again by our choice of $r$. Hence, under the law of $h+f$ (which we denote $\mathbb{P}^f$), the crossing length $\mathsf{I}_{z,r;\xi}^\varepsilon$ is multiplied by $e^{\xi K_cm_\varepsilon}$, and $\mathsf{O}_{z,r;\xi}^\varepsilon$ is unchanged. Possibly after decreasing $\varepsilon_0$, we can assume that $m_\varepsilon\geq\frac{1}{2}$; consequently
    $$
    ce^{\xi K_cm_\varepsilon}\geq c(2M/c\vee 1)\geq 2M>M,
    $$
    and so using that $\mathsf{I}_{z,r;\xi}^\varepsilon>0$,
    $$
    \mathbb P^{f}(\mathsf{O}_{z,r;\xi}^\varepsilon<c\mathsf{I}_{z,r;\xi}^\varepsilon)= \mathbb P(\mathsf{O}_{z,r;\xi}^\varepsilon<ce^{\xi K_cm_\varepsilon}\mathsf{I}_{z,r;\xi}^\varepsilon)\geq \mathbb P(\mathsf{O}_{z,r;\xi}^\varepsilon\leq M\mathsf{I}_{z,r;\xi}^\varepsilon)\geq \frac{3}{4},
    $$
    where we have used \Cref{lemma:lower_bd_M}. Now, using the Cameron--Martin theorem for the GFF \cite[Chapter 3]{BerestyckiPowell}, which gives that for all measurable events $E$
    $$
    \mathbb{P}(E)\geq \mathbb{P}^f(E)^2e^{-\|f\|_\nabla^2}
    $$
    we have
    $$
    \mathbb P (\mathsf{O}_{z,r;\xi}^\varepsilon<c\mathsf{I}_{z,r;\xi}^\varepsilon)\geq \left(\frac{3}{4}\right)^2e^{-\|f\|_\nabla^2}=:p(c)>0.
    $$
    By scale invariance of the Dirichlet norm in two
dimensions, $\|f\|_\nabla^2=K_c^2\|\phi\|_\nabla^2.$ Hence $p(c)$ is independent of $z$, $r$ and
$\varepsilon$, as required.
\end{proof}
\subsection{Concentration of annular events}

We are now able to show that at some scale we must have a cheap circuit up to a constant.

\begin{proposition}
\label{prop:GM_conc}
    Let $c>0$, $\xi\in (0,\xi_2)$ and $p=p(c)$ as in \Cref{prop:lower_bd_all_c}. Let $a_{GM}, b_{GM}$ and $c_{GM}$ be the concentration constants of \cite[Lemma 3.1]{GM-local} for $(p,s_1,s_2) = (p,\frac{1}{4}, \frac{15}{16})$. Let $z\in S, r_j=\frac{d_z}{2}4^{-j}$ and $N=|\{j\geq 0: r_j \geq 64\sqrt{\varepsilon}\}|$ be the number of eligible radii. Then for $\varepsilon \leq \varepsilon_0$,
    $$
    \mathbb P(\mathsf{O}_{z,r_j;\xi}^\varepsilon\geq c\mathsf{I}_{z,r_j;\xi}^\varepsilon\text{ for all eligible }j)\leq c_{GM}e^{-a_{GM} N}.
    $$
\end{proposition}
    \begin{proof}
        WLOG we assume $N\geq 1$, as otherwise we may take $c_{GM}\geq 1$. Let $E_j :=\{\mathsf{O}_{z,r_j;\xi}^\varepsilon< c\mathsf{I}^\varepsilon_{z,r_j;\xi}\}$ for $0\leq j<N$, and set $\overline{\mathcal A}:=\overline{\mathcal{A}(z,{r_j}/{2},{7r_j}/{8})} $. We first check the hypotheses of \cite[Lemma 3.1]{GM-local} and conclude by its application.

        \textit{Measurability}. Note that both $\mathsf{I}_{z,r_j;\xi}^\varepsilon$ and $\mathsf{O}_{z,r_j;\xi}^\varepsilon$ can be written as
        $$
\mathsf{I}_{z,r_j;\xi}^\varepsilon=\mathcal{F}^I\left(h_\varepsilon\big|_{\overline{\mathcal{A}}}\right),\quad \mathsf{O}_{z,r_j;\xi}^\varepsilon=\mathcal{F}^O\left(h_\varepsilon\big|_{\overline{\mathcal{A}}}\right),
        $$
        for functionals $\mathcal F^I,\mathcal F^O:C(\overline{\mathcal{A}})\to [0,\infty)$. Indeed, these functionals are continuous as in particular the functional $$h\mapsto \log \int_0^1e^{\xi h(P(t))}|\dot P(t)|dt$$ is $\xi$-Lipschitz with respect to the sup-norm on $C(\overline{\mathcal{A}})$ for all paths $P$ with positive Euclidean length. Hence the event $E_j$ can be written as 
        $$
        E_j=\bigg\{h_{\varepsilon}|_{\overline{\mathcal{A}}}\in B_j\bigg\}
        $$
        for some $B_j\in \mathcal{B}(C(\overline{\mathcal{A}}))$. In addition, if $h\in B_j$, $h+a\in B_j$ as adding a constant to $h$ multiplies both $\mathsf{I}_{z,r_j;\xi}^\varepsilon$ and $\mathsf{O}_{z,r_j;\xi}^\varepsilon$ by the same factor $e^{\xi a}$. Hence
        $$
         E_j=\bigg\{h_{\varepsilon}|_{\overline{\mathcal{A}}} -m_\varepsilon h^c_{r_j}(z)\in B_j\bigg\},
        $$
        and for $y\in \overline{\mathcal{A}}$, $h_\varepsilon(y)-m_\varepsilon h^c_{r_j}(z) = ((h-h_{r_j}^c(z))*k_\varepsilon)(y)$ depends only on $(h-h^c_r(z))|_{B(y,\sqrt{\varepsilon})}$. If we take $r=r_j$, $B(y,\sqrt{\varepsilon})\subset \mathcal{A}(z,r/4,15r/16)$ for all $y\in \overline{\mathcal{A}}$, and so we conclude that
        $$
        E_j\in \sigma((h-h^c_{r_j}(z))|_{\mathcal{A}(z,\,r_j/4,\, 15r_j/16)}).
        $$

        \textit{Centering.} The field $\tilde{h}(y):=h(y+z)-h^c_1(z)$ has the law of $h$, and the events $E_j$ using the field $\tilde h$ are translates of the events of $h$. In particular, as $(\tilde{h}-\tilde h^c_{r_j}(0))|_{\mathcal{A}(0,r_1,r_2)}$ is the translate of $({h}- h^c_{r_j}(z))|_{\mathcal{A}(z,r_1,r_2)}$, we may WLOG take $z=0$.

        \textit{Hypotheses of \cite[Lemma 3.1]{GM-local}} Take $s_1=1/4$, $s_2 = 15/16$; then $r_{j+1}/r_j = 1/4\leq s_1$. We extend $r_k$ for $k\geq N$ by $r_k= r_{N-1}4^{-(k-N+1)}$, and set $E_k = \Omega$ for $k\geq N$. By \Cref{prop:lower_bd_all_c}, $\mathbb P(E_{k})\geq p$ for all $k$. Setting 
        $$
        \#(N) := \sum_{j=0}^{N-1}1_{E_{j}},
        $$
        applying \cite[Lemma 3.1]{GM-local} gives that there exist constants $a_{GM}, b_{GM}, c_{GM}>0$ such that
        $$
        \mathbb P(\#(N)<b_{GM} N)\leq c_{GM}e^{-a_{GM }N}.
        $$
        Finally, noticing that
        $$
        \{\mathsf{O}_{z,r_j;\xi}^\varepsilon\geq c\mathsf{I}_{z,r_j;\xi}^\varepsilon\text{ for all eligible }j\}=\bigcap_{j=0}^{N-1}E_{j}^c=\{\#(N)=0\}\subset \{\#(N)<b_{GM}N\}
        $$
        gives the claimed concentration inequality.

    \end{proof}

    We are now in a position to estimate the expectation of $\mathsf{J}_\xi^\varepsilon(z)$ under the tilted GFF measure.

    \begin{proposition}
    \label{prop:J:_estimate}
        Let $a_0>0$, $\xi\in (0,\xi_2)$, and set $c=c(a_0,\xi)=(4/7)^{a_0\xi}$. Let $(a_{GM},b_{GM}, c_{GM})$ be the constants of \Cref{prop:GM_conc} for $c=c(a_0,\xi)$, and set
        $$
        \zeta = \zeta(\xi, a_0):=\frac{1}{2}\wedge \frac{a_{GM}}{\log 4}\in (0,1/2].
        $$
        Then, there is $C= C(\xi,a_0, a_{GM},b_{GM}, c_{GM})$ so that $\forall a\in(0, a_0]$, all $\varepsilon \leq \varepsilon_0$, $\forall z \in S$
        $$
        \mathbb E[e^{-ah_\varepsilon(z)}\mathsf J_\xi^\varepsilon(z)]\leq C\varepsilon^{-a^2/2}\left(1\wedge\left(\frac{\sqrt \varepsilon}{d_z}\right)^\zeta\right).
        $$
    \end{proposition}

    \begin{proof}
        Let $N$ be the number of eligible radii. If $N=0$, then $\mathsf{J}^\varepsilon_\xi (z)=1$, and so 
        $$
        \mathbb E[e^{-ah_\varepsilon(z)}]\leq e^{Ca^2/2}\varepsilon^{-a^2/2}\leq e^{Ca_0^2/2}\varepsilon^{-a^2/2}.
        $$
        As $N=0$, $d_z<C\sqrt{\varepsilon}$ for some constant $C$, so
        $$
\left(1\wedge\left(\frac{\sqrt \varepsilon}{d_z}\right)^\zeta\right)\geq C^{-\zeta},
        $$
        and so
        $$
        \mathbb E[e^{-ah_\varepsilon(z)}]\leq e^{Ca_0^2/2}\varepsilon^{-a^2/2}C^{\zeta}\left(1\wedge\left(\frac{\sqrt \varepsilon}{d_z}\right)^\zeta\right),
        $$
        from which the bound follows.
        
        Now let $N\geq 1$, and set $T=\bigcup_{j=0}^{N-1}\overline{\mathcal A(z,r_j/2,7r_j/8)}$. As argued with $\mathsf{I}_{z,r_j;\xi}^\varepsilon$ and $\mathsf{O}_{z,r_j;\xi}^\varepsilon$, we have that $\mathsf J^{\varepsilon}_\xi(z)= \mathcal{F}^J(h_\varepsilon|_T)$ for a bounded Borel functional $\mathcal{F}^J:C(T)\to \mathbb{R}$. Applying the Cameron--Martin theorem \cite[Chapter 3]{BerestyckiPowell} we obtain
        \begin{equation}
            \label{eq:exp_J_tilted}
        \mathbb{E}[e^{-ah_\varepsilon(z)}\mathsf{J}^\varepsilon_\xi(z)]=e^{a^2\text{Var}(h_\varepsilon(z))/2}\mathbb{E}[\mathcal F^J(h_\varepsilon|_T(\cdot)-a\text{Cov}(h_\varepsilon(\cdot), h_\varepsilon(z)))].
        \end{equation}
        By our choice of radii, every $y\in T$ satisfies, for some $j$, $|y-z|\geq r_j/2\geq 32\sqrt{\varepsilon}$, and so 
        $$
        h_\varepsilon(y)-a\text{Cov}(h_\varepsilon(y), h_\varepsilon(z))=h_\varepsilon(y) +am_\varepsilon^2 \log |y-z|=:\tilde h_\varepsilon(y),\quad \forall y\in T.
        $$
        We note that using this notation, \eqref{eq:exp_J_tilted} becomes
        $$
        \mathbb{E}[e^{-ah_\varepsilon(z)}\mathsf{J}^\varepsilon_\xi(z)]=e^{a^2\text{Var}(h_\varepsilon(z))/2}\mathbb{E}[\mathcal F^J(\tilde{h}_\varepsilon)].
        $$
        Furthermore, the function $g(y):=am_\varepsilon^2 \log |y-z|$ is radial and increasing in $|y-z|$, and thus on a circuit $C\subset \overline{\mathcal{A}(z,3r_j/4,7r_j/8)}$ one has that $g|_C\leq am_\varepsilon^2 \log (7r_j/8)$ while on a crossing $I \subset \overline{\mathcal{A}(z,r_j/2,5r_j/8)}$ one has that $g|_I\geq am_\varepsilon^2\log(r_j/2)$. 

        Now let $\tilde{\mathsf{I}}_{z,r_j;\xi}^\varepsilon$, $\tilde{\mathsf{O}}_{z,r_j;\xi}^\varepsilon$ and $\tilde{\mathsf{J}}^{\varepsilon}_\xi(z)$ be the same as ${\mathsf{I}}_{z,r_j;\xi}^\varepsilon$, ${\mathsf{O}}_{z,r_j;\xi}^\varepsilon$ and ${\mathsf{J}}^{\varepsilon}_\xi(z)$ computed using the tilted field $\tilde h_\varepsilon$. Our previous estimates show that
        $$
        \tilde{\mathsf{O}}_{z,r_j;\xi}^\varepsilon\leq \left(\frac{7r_j}{8}\right)^{\xi am_\varepsilon^2}{\mathsf{O}}_{z,r_j;\xi}^\varepsilon,\quad \tilde{\mathsf{I}}_{z,r_j;\xi}^\varepsilon\geq \left(\frac{r_j}{2}\right)^{\xi am_\varepsilon^2}{\mathsf{I}}_{z,r_j;\xi}^\varepsilon,
        $$
        and so
        $$
        \frac{\tilde{\mathsf{O}}_{z,r_j;\xi}^\varepsilon}{\tilde{\mathsf{I}}_{z,r_j;\xi}^\varepsilon}\leq\left( \frac{7}{4}\right)^{\xi a}\frac{{\mathsf{O}}_{z,r_j;\xi}^\varepsilon}{{\mathsf{I}}_{z,r_j;\xi}^\varepsilon},
        $$
        where we have used that $m_\varepsilon^2\leq 1$. Consequently,
        $$
        \{{\mathsf{O}}_{z,r_j;\xi}^\varepsilon<(4/7)^{\xi a}{\mathsf{I}}_{z,r_j;\xi}^\varepsilon\}\subset \{\tilde{\mathsf{O}}_{z,r_j;\xi}^\varepsilon< \tilde{\mathsf{I}}_{z,r_j;\xi}^\varepsilon\},
        $$
        and since $a\leq a_0$ gives $c(a_0,\xi)\leq (4/7)^{\xi a}$,
        $$
        \{{\mathsf{O}}_{z,r_j;\xi}^\varepsilon<c(a_0,\xi){\mathsf{I}}_{z,r_j;\xi}^\varepsilon\}\subset \{\tilde{\mathsf{O}}_{z,r_j;\xi}^\varepsilon< \tilde{\mathsf{I}}_{z,r_j;\xi}^\varepsilon\}.
        $$
        Therefore
        $$
        \{\mathcal{F}^J(\tilde h_\varepsilon)=1\}=\{\tilde{\mathsf {J}}_\xi^\varepsilon(z)=1\}=\bigcap_{j=0}^{N-1} \{\tilde{\mathsf{O}}_{z,r_j;\xi}^\varepsilon\geq \tilde{\mathsf{I}}_{z,r_j;\xi}^\varepsilon\}\subset\bigcap_{j=0}^{N-1} \{{\mathsf{O}}_{z,r_j;\xi}^\varepsilon\geq c(a_0,\xi){\mathsf{I}}_{z,r_j;\xi}^\varepsilon\}.
        $$
        Applying \Cref{prop:GM_conc} we obtain
        $$
        \mathbb{E}[\mathcal{F}^J(\tilde h_\varepsilon)]\leq c_{GM}e^{-a_{GM} N}.
        $$
        We recall that a radius is eligible if $r_j\geq 64\sqrt{\varepsilon}$, which by our choice of $r_j$ is equivalent to
        $$
        4^{-j}\geq \frac{128\sqrt{\varepsilon}}{d_z},
        $$
        and so, when $d_z\geq 128\sqrt{\varepsilon}$, the number of admissible radii can be estimated by
        $$
        N\geq \log_4\left(\frac{d_z}{128 \sqrt{\varepsilon}}\right).
        $$
        Since $N\geq 1$, we have $d_z\geq128\sqrt{\varepsilon}$.
Consequently,
\[
\mathbb{E}[\mathcal{F}^J(\tilde h_\varepsilon)]
\leq c_{GM}
\left(\frac{128\sqrt{\varepsilon}}{d_z}\right)^{a_{GM}/\log 4}
\leq C\left(\frac{\sqrt{\varepsilon}}{d_z}\right)^\zeta
,\]
        for some constant $C=C(\xi,a_0, a_{GM},b_{GM}, c_{GM})$. Thus
        $$
        \mathbb{E}[e^{-ah_\varepsilon(z)}\mathsf{J}^\varepsilon_\xi(z)]\leq  C e^{a^2\text{Var}(h_\varepsilon(z))/2}\left(\frac{\sqrt{\varepsilon}}{d_z}\right)^\zeta\leq C e^{Ca_0^2/2}\varepsilon^{-a^2/2}\left(\frac{\sqrt{\varepsilon}}{d_z}\right)^\zeta,
        $$
        which after redefining the constant $C$ and combining with the bound when $N=0$ gives the claimed estimate.
    \end{proof}

    We are now able to estimate $\mathsf{B}_{a;\xi}^\varepsilon(\mathbf{Q}^\varepsilon)$:
    \begin{lemma}
    \label{lemma:B_bound}
    Let $a_0>0$, $\xi\in (0,\xi_2)$, and set $c=c(a_0,\xi)=(4/7)^{a_0\xi}$. Let $(a_{GM},b_{GM}, c_{GM})$ be the constants of \Cref{prop:GM_conc} for $c=c(a_0,\xi)$, and set $\zeta$ as in \Cref{prop:J:_estimate}. Then $\exists C= C(\xi,a_0, a_{GM},b_{GM}, c_{GM})>0$ so that $\forall a\in(0, a_0]$, $\forall \varepsilon \leq \varepsilon_0$ 
    $$
    \mathbb{E}[\mathsf{B}_{a;\xi}^\varepsilon(\mathbf{Q}^\varepsilon)]\leq C\varepsilon^{-1-a^2/2+\zeta/2},
    $$
    where $\mathbf{Q}^\varepsilon$ is a partition by squares of side length $\varepsilon$ of $S$.
    \end{lemma}
    \begin{proof}
        Applying \Cref{prop:J:_estimate},
        \begin{equation}
            \label{eq:B_estimate}
        \mathbb{E}[\mathsf{B}_{a;\xi}^\varepsilon(\mathbf{Q}^\varepsilon)]=\varepsilon \sum_{Q^\varepsilon\in \mathbf Q^\varepsilon} \mathbb{E}\left[e^{-a h_\varepsilon \left(z_{Q^\varepsilon}\right)}\mathsf{J}_{\xi}^\varepsilon(z_{Q^\varepsilon})\right]\leq C \varepsilon^{1-a^2/2}\sum_{Q^\varepsilon\in \mathbf Q^\varepsilon}\left(1\wedge \left(\frac{\sqrt{\varepsilon}}{d_{z_{Q^\varepsilon}}}\right)^\zeta\right).
        \end{equation}
        We estimate the last sum. By definition, the set $F$ is a union of six line segments, and so $|\{x:\operatorname{dist}_E(x,F)\leq t\}|\leq Ct$ for $t\in (0,1]$. Now for $Q^\varepsilon$ with $d_{z_{Q^\varepsilon}}\leq t$, every $x\in Q^\varepsilon$ satisfies
        $$
\operatorname{dist}_E(x,F)\leq \|x-z_{Q^\varepsilon}\|_2+d_{z_{Q^\varepsilon}}\leq C\varepsilon+t.
        $$
        Letting $F_t:=\{x\in\mathbb C:\operatorname{dist}_E(x,F)\leq t\}$, one has $Q^\varepsilon\subset F_{t+C\varepsilon}$. As the cells $Q^{\varepsilon}$ are disjoint and have area $\varepsilon^2$,
        $$
        \varepsilon^2|\{Q^\varepsilon: d_{z_{Q^\varepsilon}}\leq t\}|=\left|\bigcup_{d_{z_{Q^\varepsilon}}\leq t}Q^\varepsilon\right|\leq |F_{t+C\varepsilon}|\leq C(t+\varepsilon),
        $$
        and so for $t\geq \varepsilon$,
        $
        |\{Q^\varepsilon: d_{z_{Q^\varepsilon}}\leq t\}|\leq Ct\varepsilon^{-2}.
        $
        Therefore
        \begin{equation}
        \label{eq:exterior_squares_estimate}
        \varepsilon^2\sum_{\substack{Q^\varepsilon\in \mathbf Q^\varepsilon\\d_{z_{Q^\varepsilon}}\leq \sqrt{\varepsilon}}}\left(1\wedge \left(\frac{\sqrt{\varepsilon}}{d_{z_{Q^\varepsilon}}}\right)^\zeta\right)\leq \varepsilon^2 |\{Q^\varepsilon: d_{z_{Q^\varepsilon}}\leq \sqrt{\varepsilon}\}|\leq C\sqrt{\varepsilon}.
        \end{equation}
        For the interior cells, i.e.~those cells that are more than $\sqrt{\varepsilon}$ away from $F$, we define
        $$
        \mathcal{D}_k :=\{Q^\varepsilon\in \mathbf{Q}^\varepsilon: d_{z_{Q^\varepsilon}}\in (2^k\sqrt \varepsilon, 2^{k+1}\sqrt{\varepsilon}]\}.
        $$
        For $Q^\varepsilon\in \mathcal D_k$, 
        $$
    \left(\frac{\sqrt{\varepsilon}}{d_{z_{Q^\varepsilon}}}\right)^\zeta \leq 2^{-k\zeta},\quad |\mathcal{D}_k|\leq C\frac{2^k\sqrt{\varepsilon}}{\varepsilon^2}.
        $$
        Consequently
        $$
        \varepsilon^2\sum_{Q^\varepsilon\in \mathcal{D}_k}\left(\frac{\sqrt{\varepsilon}}{d_{z_{Q^\varepsilon}}}\right)^\zeta \leq C\sqrt{\varepsilon}2^{k(1-\zeta)}.
        $$
        Set $K:= 0\vee \left\lceil
\log_2\frac{1}{4\sqrt\varepsilon}
\right\rceil$, which satisfies $2^K =O( \varepsilon^{-1/2})$. Therefore
        \begin{equation}
           \label{eq:interior_squares_estimate} 
        \varepsilon^2\sum_{\substack{Q^\varepsilon\in \mathbf Q^\varepsilon\\d_{z_{Q^\varepsilon}} > \sqrt{\varepsilon}}}\left(1\wedge \left(\frac{\sqrt{\varepsilon}}{d_{z_{Q^\varepsilon}}}\right)^\zeta\right)\leq C\sqrt{\varepsilon}\sum_{k=0}^K 2^{k(1-\zeta)}\leq C\sqrt{\varepsilon}2^{K(1-\zeta)}\leq C\varepsilon^{\zeta/2}.
        \end{equation}
        Combining \eqref{eq:exterior_squares_estimate} and \eqref{eq:interior_squares_estimate} and applying them in \eqref{eq:B_estimate} gives 
        $$
         \mathbb{E}[\mathsf{B}_{a;\xi}^\varepsilon(\mathbf{Q}^\varepsilon)]\leq C\varepsilon^{-1-a^2/2+\zeta/2},
        $$
        for some constant $C=C(\xi,a_0, a_{GM},b_{GM}, c_{GM})>0$.
    \end{proof}
\section{Improved dimension bounds}

The first step to obtaining the improved bounds on $d_\gamma$ is to apply Hölder interpolation together \Cref{prop:Z_c_bound} and \Cref{lemma:B_bound} to obtain a sharper comparison of the LFPP scaling exponent $\lambda$ at $\xi$ and $\eta$.

    \begin{theorem}
    \label{thm:lambda_comparison}
        Let $c>0$, $\xi\in (0,\xi_2)$ and $\eta\in [0,\xi)$. Then there exists $\delta=\delta(\xi,c)\in \left(0,\frac{1}{4}\right]$ independent of $\eta$ so that
        $$
        \lambda(\eta)\geq \frac{\eta+c}{\xi+c}\lambda(\xi) -\frac{\xi-\eta}{\xi+c}\left(1+\frac{c^2}{2}-\delta(\xi,c)\right).
        $$
    \end{theorem}
    \begin{proof}
        Fix $c>0$, $\xi\in (0,\xi_2)$ and $\eta\in [0,\xi)$. Set $\theta:=\frac{\eta+c}{\xi+c}\in (0,1)
        $, and let $P_\xi^\varepsilon\in \mathcal{G}_{\xi}^{\varepsilon;LR}$ be a geodesic realizing $D_\xi^\varepsilon(K_L,K_R;S)$. By Hölder's inequality
        $$
       D_\eta^\varepsilon(K_L,K_R;S)\leq \ell_\eta^\varepsilon(P_\xi^\varepsilon)\leq \ell_\xi^\varepsilon(P_\xi^\varepsilon)^\theta Z_{c}^\varepsilon(P_\xi^\varepsilon)^{1-\theta}=D_\xi^\varepsilon(K_L,K_R;S)^\theta Z_{c}^\varepsilon(P_\xi^\varepsilon)^{1-\theta}.
        $$
        Applying  \Cref{lemma:B_bound} with $a=a_0=c$ together with Markov's inequality gives that, for all $\varepsilon$ small enough and for all $s>0$
        $$
    \mathbb{P}\left(\mathsf{B}_{c;\xi}^\varepsilon(\mathbf{Q}^\varepsilon)>\varepsilon^{-1-c^2/2+\zeta/2-s/2}\right)\leq C\varepsilon^{s/2}\xrightarrow{\varepsilon\to 0}0.
        $$
        Since $\Omega_\varepsilon(\mathbf{Q}^\varepsilon)=o_\mathbb P(\log \varepsilon^{-1})$, after applying \Cref{prop:Z_c_bound} one obtains that, with probability tending to one as $\varepsilon\to 0$,
        $$
        Z_c^\varepsilon(P)\leq \sqrt{2}\varepsilon^{-1-c^2/2+\zeta/2-s},
        $$
        simultaneously for every  $P\in \mathcal{G}_\xi^{\varepsilon;LR}$. Since $K_L,K_R\subset S^\circ$, we have
\[
D(K_L,K_R;\mathbb C,\xi h_\varepsilon^*)
\leq D(K_L,K_R;S,\xi h_\varepsilon^*)
\leq D(K_L,K_R;S^\circ,\xi h_\varepsilon^*).
\]
By \cite[Propositions 1.1 and 4.1]{DG20b},
both the leftmost and rightmost quantities are
$\varepsilon^{\lambda(\xi)+o_{\mathbb P}(1)}$,
and hence so is the middle quantity.
Furthermore, by the uniform approximation of the
exact heat kernel mollification by its localized
counterpart \cite[Lemma 2.1]{DFGPS}, we obtain
\[
\frac{\log D_\xi^\varepsilon(K_L,K_R;S)}
{\log\varepsilon}
\xrightarrow{\mathbb P}\lambda(\xi).
\]
        Consequently, for every $s>0$
        $$
        \mathbb P(D_\xi^\varepsilon(K_L,K_R;S)>\varepsilon^{\lambda(\xi)-s})\xrightarrow{\varepsilon\to 0}0.
        $$
        Combining these estimates yields, with high probability,
        $$D_\eta^\varepsilon(K_L,K_R;S)\leq \left(\varepsilon^{\lambda(\xi)-s}\right)^\theta\left(\sqrt{2}\varepsilon^{-1-c^2/2+\zeta/2-s}\right)^{1-\theta},
        $$
        and taking logarithms one has, with high probability
        $$
        \frac{\log D_\eta^\varepsilon(K_L,K_R;S)}{\log \varepsilon}\geq \theta \lambda(\xi)-(1-\theta)\left(1+\frac{c^2}{2}-\frac{\zeta}{2}\right)-s+\frac{(1-\theta)\log \sqrt{2}}{\log \varepsilon}.
        $$
        Letting $\varepsilon\downarrow 0$, we obtain
        $$
        \lambda(\eta)\geq \theta \lambda(\xi)-(1-\theta)\left(1+\frac{c^2}{2}-\frac{\zeta}{2}\right)-s,
        $$
        and letting $s\to 0$ yields
        $$
        \lambda(\eta)\geq \theta \lambda(\xi)-(1-\theta)\left(1+\frac{c^2}{2}-\frac{\zeta}{2}\right).
        $$
        Substituting our value of $\theta$ and setting $\delta(\xi,c) :=\zeta(\xi,c)/2$ which satisfies $\delta(\xi,c)\in \left(0,\frac{1}{4}\right]$ gives
        $$
    \lambda(\eta)\geq \frac{\eta+c}{\xi+c}\lambda(\xi) -\frac{\xi-\eta}{\xi+c}\left(1+\frac{c^2}{2}-\delta(\xi,c)\right),
        $$
        which is the claimed bound.
    \end{proof}
    \begin{remark}
        \Cref{thm:lambda_comparison} provides an improved comparison
between the LFPP scaling exponents at distinct parameters.
Recalling the relation
\[
    \lambda(\xi_\gamma)=1-\frac{2+\gamma^2/2}{d_\gamma},
\]
we can translate these comparison inequalities into bounds
on the Hausdorff dimension $d_\gamma$ of LQG by taking either $\xi$ or $\eta$ to be the distinguished
parameter $\xi_*=1/\sqrt{6}$, for which $\lambda(\xi_*)=1/6$. This is effectively the content of the proof of \Cref{thm:main_dimension_bounds} below.
\end{remark}
       \begin{proof}[Proof of \Cref{thm:main_dimension_bounds}]
    We split our proof into the upper and lower bounds.

        \textit{Lower bound:} By \Cref{thm:lambda_comparison} with $\xi=\xi_*$ we have that $\forall c>0,\exists \delta(c)>0$ such that $\forall \eta\in [0,\xi_*)$
        $$
        \lambda(\eta)\geq \frac{1}{6}+\left(\frac{\frac{7}{6}+\frac{c^2}{2}}{\frac{1}{\sqrt{6}}+c}-\frac{\delta(c)}{\frac{1}{\sqrt{6}}+c}\right)(\eta-\xi_*).
        $$
        We pick $c$ to minimize
        $
        f(c) =\frac{\frac{7}{6}+\frac{c^2}{2}}{\frac{1}{\sqrt{6}}+c},
        $
        which yields $c_*=\frac{\sqrt{15}-1}{\sqrt{6}}$ as the global minimizer, and in addition $f(c_*)=c_*$. Setting
        $
        \tau:=\frac{\delta(c_*)}{\xi_*+c_*}\in \left(0,\frac{1}{4\sqrt{5/2}}\right]
        $ we obtain, for $\eta\in [0,\xi_*)$
        $$
    \lambda(\eta)\geq \frac{1}{6}+(c_*-\tau)(\eta-\xi_*).
        $$
        Now fix $\gamma\in (0,\gamma_*)$. By definition of $\lambda$ and $\xi_\gamma=\gamma/d_\gamma$,
        $$
        1-\frac{2+\gamma^2/2}{d_\gamma}\geq \frac{1}{6}+(c_*-\tau)\left(\frac{\gamma}{d_\gamma}-\frac{1}{\sqrt{6}}\right),
        $$
        which after rearranging gives
        $$
        d_\gamma \geq \frac{12+3\gamma^2+6(c_*-\tau)\gamma}{5+\sqrt{6}(c_*-\tau)}=\frac{12+3\gamma^2+(3\sqrt{10}-\sqrt{6}-6\tau)\gamma}{4+\sqrt{15}-\sqrt{6}\tau},
        $$
        as claimed.

        To show that $R_\tau(\gamma)>R_0(\gamma)$ for $\gamma\in (0,\gamma_*)$, consider
        $
        f_\gamma(m)=\frac{12+3\gamma^2+6m\gamma}{5+\sqrt{6}m}.
        $
        A computation gives that
        $$
        f'_\gamma(m)=\frac{-3\sqrt{6}(\gamma-\gamma_*)(\gamma-\sqrt{6})}{(5+\sqrt{6}m)^2}<0
        $$
        where the inequality follows as $\gamma\in (0,\gamma_*)$, and so $f_\gamma$ is decreasing on $[c_*-\tau, c_*]$. Therefore
        $$
        R_\tau(\gamma)=f_\gamma(c_*-\tau)>f_\gamma(c_*)=R_0(\gamma),
        $$
        showing $R_\tau(\gamma)>R_0(\gamma)$.

    \textit{Upper bound:} Fix $\gamma\in(\gamma_*,2)$ and set $\xi_\gamma=\gamma/d_\gamma$. Applying \Cref{thm:lambda_comparison} with $\xi=\xi_\gamma$ and $\eta=\xi_*$, for every $c>0$ there exists $\delta(\xi_\gamma,c)>0$ so that
    $$
    \lambda(\xi_\gamma)\leq \frac{1}{6}+\frac{\frac{7}{6}+\frac{c^2}{2}-\delta(\xi_\gamma,c)}{\frac{1}{\sqrt{6}}+c}\left(\xi_\gamma-\xi_*\right).
    $$
    Picking $c_*$ to minimize $f(c) =\frac{\frac{7}{6}+\frac{c^2}{2}}{\frac{1}{\sqrt{6}}+c}$
    gives $c_* =\sqrt{\frac{5}{2}}-\frac{1}{\sqrt{6}}$ and $f(c_*)=c_*$. Define
    $\tau_\gamma:=\frac{\delta(\xi_\gamma,c_*)}{\xi_*+c_*}\in \left(0,\frac{1}{4\sqrt{5/2}}\right].
    $
    Substituting $c=c_*$ and using the definition of $\lambda$ one obtains
    $$
    1-\frac{2+\gamma^2/2}{d_\gamma}\leq \frac{1}{6}+(c_*-\tau_\gamma)\left(\frac{\gamma}{d_\gamma}-\frac{1}{\sqrt{6}}\right).
    $$
    Rearranging, this becomes
    $$
    d_\gamma\leq \frac{2+\frac{\gamma^2}{2}+(c_*-\tau_\gamma)\gamma}{\frac{5}{6}+\frac{c_*-\tau_\gamma}{\sqrt{6}}}=\frac{12+3\gamma^2+(3\sqrt{10}-\sqrt{6}-6\tau_\gamma)\gamma}{4+\sqrt{15}-\sqrt{6}\tau_\gamma}=R_{\tau_\gamma}(\gamma).
    $$
    To show that $R_{\tau_\gamma}(\gamma)<R_{0}(\gamma)$ for $\gamma\in (\gamma_*,2)$, we define
    $$
g_\gamma(m):=\frac{2+\gamma^2/2+m\gamma}{5/6+m/\sqrt{6}}.
    $$
    Note that $R_{\tau_\gamma}(\gamma)=g_\gamma(c_*-\tau_\gamma)$, so we aim to show that $g_\gamma$ is increasing on $[c_*-\tau_\gamma,c_*]$. But note that
    $$
    g_\gamma'(m)=-\frac{(\gamma-\gamma_*)(\gamma-\sqrt{6})}{2\sqrt{6}(5/6+m/\sqrt{6})^2}>0,
    $$
    as $\gamma\in (\gamma_*,2)$. So $g_\gamma$ is increasing, and indeed $R_{\tau_\gamma}(\gamma) =g_\gamma(c_*-\tau_\gamma)<g_\gamma(c_*)=R_0(\gamma).$
\end{proof}

\printbibliography

@book{AdlerTaylor,
  author    = {Adler, Robert J. and Taylor, Jonathan E.},
  title     = {Random Fields and Geometry},
  series    = {Springer Monographs in Mathematics},
  publisher = {Springer},
  year      = {2007},
  note      = {Theorem 2.1.1: Borell--TIS inequality; Theorem 1.3.3: Dudley's entropy bound},
  doi       = {10.1007/978-0-387-48116-6}
}

@book{BerestyckiPowell,
  author    = {Berestycki, Nathana{\"e}l and Powell, Ellen},
  title     = {Gaussian Free Field and Liouville Quantum Gravity},
  publisher = {Cambridge University Press},
  series    = {Cambridge Studies in Advanced Mathematics},
  year      = {2025},
  doi       = {10.1017/9781009405492}
}

@article{Ang19,
  author  = {Ang, Morris},
  title   = {Comparison of discrete and continuum {Liouville} first passage percolation},
  journal = {Electronic Communications in Probability},
  volume  = {24},
  year    = {2019},
  pages   = {1--12},
  eid     = {64},
  eprint  = {1904.09285},
  archivePrefix = {arXiv},
  note    = {Theorem 1.8: $\lambda(\xi)\ge 0$; Theorem 1.9: $d_\gamma\ge 2+\gamma^2/2$},
  doi     = {10.1214/19-ECP270}
}

@article{DDDF,
  author  = {Ding, Jian and Dub{\'e}dat, Julien and Dunlap, Alexander and Falconet, Hugo},
  title   = {Tightness of {Liouville} first passage percolation for $\gamma\in(0,2)$},
  journal = {Publications Math{\'e}matiques de l'IH{\'E}S},
  volume  = {132},
  year    = {2020},
  pages   = {353--403},
  eprint  = {1904.08021},
  archivePrefix = {arXiv},
  doi     = {10.1007/s10240-020-00121-1}
}

@article{DG18,
  author  = {Ding, Jian and Gwynne, Ewain},
  title   = {The fractal dimension of {Liouville} quantum gravity: universality, monotonicity, and bounds},
  journal = {Communications in Mathematical Physics},
  volume  = {374},
  year    = {2020},
  pages   = {1877--1934},
  eprint  = {1807.01072},
  archivePrefix = {arXiv},
  note    = {Theorems 1.1, 1.2, 1.5; Proposition 1.7; Lemma 2.5; equation (1.16)},
  doi     = {10.1007/s00220-019-03487-4}
}

@article{DG20b,
  author  = {Ding, Jian and Gwynne, Ewain},
  title   = {Tightness of supercritical {Liouville} first passage percolation},
  journal = {Journal of the European Mathematical Society},
  volume  = {25},
  number  = {10},
  year    = {2023},
  pages   = {3833--3911},
  doi     = {10.4171/JEMS/1273},
  eprint  = {2005.13576},
  archivePrefix = {arXiv}
}

@article{DFGPS,
  author  = {Dub{\'e}dat, Julien and Falconet, Hugo and Gwynne, Ewain and Pfeffer, Joshua and Sun, Xin},
  title   = {Weak {LQG} metrics and {Liouville} first passage percolation},
  journal = {Probability Theory and Related Fields},
  volume  = {178},
  year    = {2020},
  pages   = {369--436},
  eprint  = {1905.00380},
  archivePrefix = {arXiv},
  note    = {Lemmas 2.1 and 2.6; equation (2.3)},
  doi     = {10.1007/s00440-020-00979-6}
}

@article{DS11,
  author  = {Duplantier, Bertrand and Sheffield, Scott},
  title   = {{Liouville} quantum gravity and {KPZ}},
  journal = {Inventiones Mathematicae},
  volume  = {185},
  year    = {2011},
  pages   = {333--393},
  note    = {Proposition 3.1 and Section 3.1},
  doi     = {10.1007/s00222-010-0308-1}
}

@article{FG,
  author  = {Fan, Zherui and Goswami, Subhajit},
  title   = {Roughness of geodesics in {Liouville} quantum gravity},
  journal = {Annales de l'Institut Henri Poincar{\'e}, Probabilit{\'e}s et Statistiques},
  volume  = {60},
  number  = {3},
  year    = {2024},
  pages   = {2194--2210},
  eprint  = {2205.00676},
  archivePrefix = {arXiv},
  note    = {Equation (1.6); Theorems 1.1 and 1.6; Remark 1.8; Section 4, equations (4.2)--(4.7)},
  doi     = {10.1214/23-AIHP1377}
}

@article{GM-local,
  author  = {Gwynne, Ewain and Miller, Jason},
  title   = {Local metrics of the {Gaussian} free field},
  journal = {Annales de l'Institut Fourier},
  volume  = {70},
  number  = {5},
  year    = {2020},
  pages   = {2049--2075},
  eprint  = {1905.00379},
  archivePrefix = {arXiv},
  note    = {Lemmas 2.1 and 3.1},
  doi     = {10.5802/aif.3398}
}

@article{GM-exist,
  author  = {Gwynne, Ewain and Miller, Jason},
  title   = {Existence and uniqueness of the {Liouville} quantum gravity metric for $\gamma\in(0,2)$},
  journal = {Inventiones Mathematicae},
  volume  = {223},
  year    = {2021},
  pages   = {213--333},
  eprint  = {1905.00383},
  archivePrefix = {arXiv},
  doi     = {10.1007/s00222-020-00991-6}
}

@article{GP19,
  author  = {Gwynne, Ewain and Pfeffer, Joshua},
  title   = {Bounds for distances and geodesic dimension in {Liouville} first passage percolation},
  journal = {Electronic Communications in Probability},
  volume  = {24},
  year    = {2019},
  eid     = {56},
  eprint  = {1903.09561},
  archivePrefix = {arXiv},
  note    = {Equations (1.4)--(1.5); Theorems 2.1 and 2.3; Corollaries 2.2, 2.5, 2.7; Remark 2.6},
  doi     = {10.1214/19-ECP248}
}

@article{GP-KPZ,
  author  = {Gwynne, Ewain and Pfeffer, Joshua},
  title   = {{KPZ} formulas for the {Liouville} quantum gravity metric},
  journal = {Transactions of the American Mathematical Society},
  volume  = {375},
  year    = {2022},
  pages   = {8297--8324},
  eprint  = {1905.11790},
  archivePrefix = {arXiv},
  note    = {Hausdorff dimension of the LQG metric; Corollary 1.10},
  doi     = {10.1090/tran/8085}
}

@article{MS-BM1,
  author  = {Miller, Jason and Sheffield, Scott},
  title   = {{Liouville} quantum gravity and the
             {Brownian} map {I}: the {QLE}$(8/3,0)$ metric},
  journal = {Inventiones Mathematicae},
  volume  = {219},
  year    = {2020},
  pages   = {75--152},
  eprint  = {1507.00719},
  archivePrefix = {arXiv},
  doi     = {10.1007/s00222-019-00905-1}
}

@article{MS-BM2,
  author  = {Miller, Jason and Sheffield, Scott},
  title   = {{Liouville} quantum gravity and the
             {Brownian} map {II}: geodesics and
             continuity of the embedding},
  journal = {Annals of Probability},
  volume  = {49},
  number  = {6},
  year    = {2021},
  pages   = {2732--2829},
  eprint  = {1605.03563},
  archivePrefix = {arXiv},
  doi     = {10.1214/21-AOP1506}
}

@article{LG07,
  author  = {{Le~Gall}, Jean-Fran{\c{c}}ois},
  title   = {The topological structure of scaling limits
             of large planar maps},
  journal = {Inventiones Mathematicae},
  volume  = {169},
  year    = {2007},
  pages   = {621--670},
  eprint  = {math/0607567},
  archivePrefix = {arXiv},
  doi     = {10.1007/s00222-007-0059-9},
    shorthand = {LG07}

}

@article{MM06,
  author  = {Marckert, Jean-Fran{\c{c}}ois and Mokkadem, Abdelkader},
  title   = {Limit of normalized quadrangulations:
             the {Brownian} map},
  journal = {Annals of Probability},
  volume  = {34},
  number  = {6},
  year    = {2006},
  pages   = {2144--2202},
  eprint  = {math/0403398},
  archivePrefix = {arXiv},
  doi     = {10.1214/009117906000000557}
}

@inproceedings{DDG22,
  author    = {Ding, Jian and Dub{\'e}dat, Julien
               and Gwynne, Ewain},
  title     = {Introduction to the {Liouville} quantum
               gravity metric},
  booktitle = {Proceedings of the International
               Congress of Mathematicians 2022},
  volume    = {6},
  pages     = {4212--4244},
  year      = {2022},
  doi       = {10.4171/ICM2022/40},
  eprint    = {2109.01252},
  archivePrefix = {arXiv},
  primaryClass  = {math.PR}
}

@article{KPZ88,
  author  = {Knizhnik, Vadim G. and Polyakov, Alexander M.
             and Zamolodchikov, Alexander B.},
  title   = {Fractal Structure of {2D}-Quantum Gravity},
  journal = {Modern Physics Letters A},
  volume  = {3},
  number  = {8},
  pages   = {819--826},
  year    = {1988},
  doi     = {10.1142/S0217732388000982}
}
\end{document}